\documentclass{article}
\usepackage{amsmath, amssymb, amsthm, enumerate}
\usepackage{cases}
\usepackage{color,xcolor}
\usepackage{graphicx}
\usepackage{subfig}
\usepackage{epstopdf}
\usepackage{multirow}
\usepackage{rotating}
\usepackage{booktabs}
\usepackage{tikz}
\usepackage{color}
\usepackage{makecell}
\usepackage{hyperref}
\usepackage[ruled,linesnumbered]{algorithm2e}
\allowdisplaybreaks[4]

\usepackage[symbol]{footmisc}

\usepackage{amsmath,amssymb,amsthm,enumerate,mathrsfs}
\newtheorem{theorem}{Theorem}[section]

\newtheorem{lemma}[theorem]{Lemma}

\theoremstyle{definition}
\newtheorem{definition}[theorem]{Definition}

\newtheorem{remark}[theorem]{Remark}

\graphicspath{{figures/}}

\numberwithin{equation}{section}

\begin{document}
\makeatletter

\begin{center}
\large{\bf Parallel $\ell_{2,0}$ Row-Sparse Constrained Subspace Clustering\footnote{This work was supported in part by the National Natural Science Foundation of China (12601595, 12371306, 12501428), and the Natural Science Foundation of Shandong Province, China (ZR2023QA026).}}
\end{center}\vspace{5mm}
\begin{center}
\textsc{Wentao Qu\footnote{School of Mathematics and Statistics, Jiangsu Normal University, Xuzhou 221009, P. R. China. Email: wtqu@jsnu.edu.cn.}, 
 Xianchao Xiu\footnote{School of Mechatronic Engineering and Automation, Shanghai University, Shanghai 200072, P. R. China. Email: xcxiu@shu.edu.cn.},	
 Jun Sun\footnote{School of Mathematics and Statistics, Linyi University, Linyi 276000, P. R. China. Email: sunjun@lyu.edu.cn.}$^,$\footnote{Corresponding author.},
 and Lingchen Kong\footnote{School of Mathematics and Statistics, Beijing Jiaotong University, Beijing 100044, P. R. China. Email: lchkong@bjtu.edu.cn.}
}\end{center}

\vspace{2mm}

\footnotesize{
\noindent\begin{minipage}{14cm}
{\bf Abstract:}
Traditional subspace clustering methods often incur substantial computational and storage costs when processing large-scale high-dimensional data. Although parallel computing frameworks provide an effective avenue for scalability, it remains challenging to balance coefficient sparsity and global consistency. To address these issues, this paper proposes a parallel $\ell_{2,0}$ row-sparse constrained subspace clustering model (PRSSC). This model incorporates a Frobenius norm regularization for reconstruction accuracy while introducing an $\ell_{2,0}$ constraint to achieve row sparsity of the coefficient matrix. Theoretically, the relationship between Karush-Kuhn-Tucker points, local minimizers, and stationary points is established. Algorithmically, a Newton-augmented Lagrangian algorithm is developed, and its global convergence is established. Furthermore, a support point-based dictionary initialization strategy is introduced, which improves computational efficiency while preserving clustering performance. Finally, extensive experiments validate the superiority of the proposed method in terms of clustering performance, robustness, and computational efficiency.
\end{minipage}
 \\[5mm]

\noindent{\bf Keywords:} {Subspace clustering; parallel optimization; row sparse constraints; Newton augmented Lagrange algorithm}\\
\noindent{\bf Mathematics Subject Classification:} {49M05; 90C30; 65K05}

\hbox to14cm{\hrulefill}\par

\section{Introduction}

With the rapid development of data acquisition and storage technologies, large-scale high-dimensional data have become prevalent in numerous fields including machine learning, computer vision, and medical imaging. Such data typically lead to substantial computational and storage costs, whereas direct analysis in the original space suffers from redundant features, noise, and the curse of dimensionality. Hence, it is essential to mine the intrinsic low-dimensional structure of high-dimensional data with acceptable computational cost. 

Subspace clustering provides a useful framework for this purpose, which assumes that high-dimensional data approximately lie in a union of low-dimensional linear or affine subspaces and aims to recover the underlying subspace partition \cite{miao2025comprehensive}. Under this assumption, the clustering task can be formulated as identifying the latent subspaces to which different samples belong. Over the past few decades, subspace clustering has been widely applied in fields such as face recognition, object segmentation, image processing, and bioinformatics \cite{qu2023survey}. Among subspace clustering methods, self-representation-based methods have attracted widespread attention due to their excellent modeling capabilities and solid theoretical foundation. They exploit the linear dependence among samples from the same subspace by representing each sample using other samples \cite{qin2023maximum}. Let $Z=[z_1,\ldots,z_n]\in\mathbb{R}^{p\times n}$ denote the data matrix. The self-representation model can be expressed as
\begin{equation}\label{self_expression}
	Z \approx DX,
\end{equation}
where $D\in\mathbb{R}^{p\times m}$ is a dictionary matrix and $X\in\mathbb{R}^{m\times n}$ is the corresponding coefficient matrix. The nonzero structure of $X$ encodes the relationships among samples and provides the affinity information required for subsequent spectral clustering. Therefore, an appropriate structural constraint on $X$ is crucial for obtaining representative and discriminative subspace representations.

From an optimization perspective, the self-representation model \eqref{self_expression} can be written as
\begin{equation*}\label{GSC_model}
	\min_{X\in\mathcal{X}}
	{
		\mathcal{F}(Z-DX)+\mathcal{R}(X)
		},
\end{equation*}
where $\mathcal{F}(\cdot)$ measures the reconstruction error, which is commonly chosen as the least-squares loss. $\mathcal{R}(\cdot)$ is the penalty function used to impose sparsity, low-rank structure, or other prior information, and $\mathcal{X}$ denotes an appropriate constraint set. For noisy observations, an explicit error variable $E$ may be introduced
\begin{equation*}\label{GSC_error_model}
	\min_{X,E}	{\mathcal{F}(E)+\mathcal{R}(X)	}	\quad	\text{s.t.}\quad	Z=DX+E,~~ X\in\mathcal{X}.
\end{equation*}
Existing methods mainly differ in their choices of loss functions, structural regularizers, constraints, and numerical schemes. 
For example, sparse subspace clustering (SSC) \cite{Elhamifar2013} promotes sparse representation through the $\ell_1$ norm and is effective in capturing local linear relationships among samples. Low-rank representation (LRR) \cite{Liu2010} instead employs the nuclear norm to characterize global low-rank structure, while least squares regression (LSR) \cite{Lu2012} imposes smoothness via the Frobenius norm.
Furthermore, nonconvex sparse regularizers or constraints \cite{brbic2020} and nonconvex low-rank penalties or constraints \cite{ding2025nonconvex} have been investigated to achieve more accurate structural representations by overcoming the limitations of conventional convex surrogates. To further improve representation quality and robustness, nonconvex sparse or low-rank regularizers/constraints \cite{brbic2020,ding2025nonconvex} have been introduced, often yielding more discriminative subspace representations. 
These studies have established the basic modeling and algorithmic framework of subspace clustering.

However, their direct application to large-scale data remains computationally demanding. Many methods require an $n\times n$ representation or affinity matrix, resulting in quadratic memory growth with respect to the sample size. Low-rank formulations typically involve large-scale singular value decompositions, while sparse models may require repeated solutions of nonsmooth optimization subproblems. Moreover, centralized ADMM and first-order schemes usually update all variables at each iteration, which can lead to substantial computational and communication costs as the problem size increases. Reducing these costs without sacrificing representation quality is therefore a central issue in large-scale subspace clustering. Parallel and distributed optimization provides a natural means of addressing this difficulty. Parallel stochastic gradient methods \cite{zinkevich2010parallelized,huang2026accelerated} distribute gradient computations across multiple workers, while parallel coordinate descent methods \cite{richtarik2016parallel,lopes2026parallel} exploit coordinate or block separability to reduce the cost of each iteration. Asynchronous schemes \cite{lian2015asynchronous,gratton2026stochastic} further relax synchronization requirements by allowing updates based on delayed information. For constrained optimization, parallel augmented Lagrangian and ADMM-type methods \cite{you2025inexact,deng2017parallel} decompose a large problem into smaller subproblems that can be solved concurrently. Second-order parallel methods based on Hessian information or quasi-Newton approximations \cite{huang2010parallel,failer2020parallel} have also shown promise for large-scale nonconvex optimization.

These ideas have been incorporated into large-scale subspace clustering. Liu et al. \cite{liu2016decentralized} developed an ADMM-based distributed framework for subspace clustering and subsequently introduced asynchronous randomized mechanisms to improve parallel efficiency \cite{liu2017parallel}. Li et al. \cite{li2022large} proposed an independent distributed framework applicable to LRR, SSC, and LSR. More recently, methods combining subspace partitioning, dictionary learning, and online updating \cite{huang2024distributed,chen2023two,chen2025online} have further improved scalability on large datasets. 
Tran et al. \cite{tran2026parallel} developed a parallel subspace clustering framework based on attribute graphs to improve the scalability on large-scale datasets. Qu et al. \cite{qu2026fast} proposed an $\ell_0$ elastic net subspace clustering method combined with a support-point-based dictionary update strategy, achieving lower computational cost while maintaining clustering accuracy. Despite this progress, two closely related challenges remain to be addressed. One is that existing parallel methods typically reduce computational cost through data partitioning, dictionary compression, or approximate updates, which may weaken the ability of the representation model to preserve structural information. The other is that commonly used convex sparsity surrogates do not directly characterize the desired row-sparse pattern. An $\ell_{2,0}$ row-sparsity constraint, by contrast, directly controls the number of nonzero rows and is therefore well suited to selecting a small set of representative samples for the entire dataset \cite{li2025solving,qu2024distributed}. However, this direct formulation introduces nonconvexity, nonsmoothness, and combinatorial structure, making both optimality analysis and efficient numerical solution considerably more challenging.  Therefore, the main issue addressed in this paper is how to combine explicit row-sparse modeling with a parallel optimization framework suitable for large-scale subspace clustering.

Inspired by the above observations, in this paper, we propose a parallel $\ell_{2,0}$ row-sparse constrained subspace clustering framework, termed PRSSC. By imposing an $\ell_{2,0}$ row-sparsity constraint, PRSSC controls the number of dictionary samples involved in data representation, thereby balancing reconstruction capability with sparsity, interpretability, and scalability. Theoretically, we investigate the optimality conditions of PRSSC and establish relationships between Karush-Kuhn-Tucker (KKT) points, local minimizers, and stationary points. Algorithmically, we develop an efficient Newton augmented Lagrangian method that exploits the second-order structure of the problem. It also has proven that the generated sequence converges to a stationary point. Additionally, a support-point-based dictionary initialization strategy is introduced to improve the quality of the initial solution and clustering performance. Finally, comprehensive experiments conducted on six public datasets validate the effectiveness and robustness of the proposed method.

The remainder of this paper is organized as follows. Section~\ref{sec_pre} introduces the preliminaries. Section~\ref{sec_mod} proposes the parallel $\ell_{2,0}$ row-sparse constrained subspace clustering model and investigates its optimality conditions. Section~\ref{alg} develops a Newton augmented Lagrangian algorithm with theoretical guarantees, and presents the support--point--based dictionary initialization strategy. Section~\ref{exp} validates the superiority of the proposed method via extensive numerical experiments. Finally, Section~\ref{con} concludes this paper.

\section{Preliminaries}\label{sec_pre}

Throughout this paper, all matrices are represented by uppercase letters (e.g., $X$), and all vectors are represented by lowercase bold letters (e.g., $\mathbf{x}$). For two vectors $\mathbf{x}$ and $\mathbf{y}$ of the same size, $x_i$ stands for its $i$-th element, and $\mathbf{x}\geq \mathbf{y}$ means that $x_i\geq y_i$ for any $i$. The $\ell_2$ norm of $\mathbf{x}\in\mathbb{R}^n$ is defined by $\|\mathbf{x}\|_2 = \sqrt{\sum_{i=1}^{n} x_i^2}$. 
For a matrix $X\in\mathbb{R}^{n\times p}$, the $i$-th row and the $ij$-th element are represented by $X_{i.}\in\mathbb{R}^{p}$ and $X_{ij}\in\mathbb{R}$, respectively. Moreover, the Frobenius norm  of $X$ is defined as $\|X\|_\textrm{F}^2 = \sum_{i=1}^{n}\sum_{j=1}^{p} X_{ij}^2$. 
The $\ell_{2,0}$-norm counts the number of nonzero rows, defined as $ \|X\|_{2,0} = \sum_{i=1}^n \mathbb{I}(\|X_{i\cdot}\|_2\neq 0)$ with $\mathbb{I}(\cdot)$ being the indicator function. Denote $\mathcal{C}: = \{X\in\mathbb{R}^{n\times p}: \|X\|_{2,0}\leq s\}$ as the row-wise sparsity constrained set with sparsity $s$. 
For index sets $\textrm{T}$ and $\textrm{T}'$, let $|\textrm{T}|$ be cardinality of $\textrm{T}$, and let $(X)_{\textrm{T}}$ denote the submatrix of $X$ consisting of rows indexed by $\textrm{T}$. Similarly, $(X)_{\textrm{T}\textrm{T}'}$ denotes the submatrix with rows indexed by $\textrm{T}$ and columns indexed by $\textrm{T}'$. For a differentiable function $f(X):  \mathbb{R}^{n\times p}\rightarrow \mathbb{R}$, the gradient of $f$ with respect to $X$ is denoted by $\nabla f(X)$. Additional notation will be introduced wherever it appears.

The following will introduce some definitions and properties used in this paper. For a closed and nonempty set $\Omega$, the projection of $Y$ onto $\Omega$ is defined as 
\begin{equation*}
	\mathcal{P}_{\Omega}(Y) = \mathop{\arg\min}\limits_{X\in\Omega} \|X-Y\|_\textrm{F}^2.
\end{equation*}
Since $\mathcal{C}$ is nonconvex, the projection may not be unique; in this case, any minimizer may be selected.  
Specifically, let $M_i(Y)$ be the $i$-th largest value among the row norms $\|Y_{i.}\|_2$, i.e.,
\begin{equation*}
	M_1(Y)  \geq M_2(Y)\geq \ldots\geq M_n(Y),
\end{equation*}
in which $M_1(Y) := \max_i \|Y_{i.}\|_2$ and $M_n(Y):= \min_i \|Y_{i.}\|_2$. 
If $M_s(Y) = 0$ or $M_s(Y) >M_{s+1}(Y)$, then the projection $\mathcal{P}_{\mathcal{C}}(Y)$ can be uniquely determined by
\begin{equation}\label{eq:ps}
	(\mathcal{P}_{\mathcal{C}}(Y))_{j.} = \begin{cases}
		Y_{j.}, & \|Y_{j.}\|_2\geq M_s(Y),\\
		0, & \|Y_{j.}\|_2 < M_s(Y).
	\end{cases}
\end{equation}
Otherwise, if $M_s(Y) =M_{s+1}(Y)\neq 0$, then 
\begin{equation}\label{eq:ps2}
	(\mathcal{P}_{\mathcal{C}}(Y))_{j.} = \begin{cases}
		Y_{j.}, & \|Y_{j.}\|_2> M_s(Y),\\
		Y_{j.}~\text{or}~0, & \|Y_{j.}\|_2= M_s(Y),\\
		0, & \|Y_{j.}\|_2 < M_s(Y),
	\end{cases}
\end{equation}
and $\|\mathcal{P}_{\mathcal{C}}(Y)\|_{2,0} = s$.

Next, we recall the tangent cone and the normal cone related to the sparsity-constrained sets, which plays a vital role in characterizing optimality conditions and convergence properties.
\begin{definition}[Tangent cone and normal cone, \cite{rockafellar2009variational}]\label{def_cone}
	Let $\Omega$ be a closed set and $X\in\Omega$. The tangent cone $\mathcal{T}_\Omega(X)$ and the normal cone $\mathcal{N}_\Omega(X)$ to $\Omega$ at $X$ are defined by
	\begin{equation*}
		\mathcal{T}_\Omega(X) = \{U\in\mathbb{R}^{n\times p}:\exists \{X^t\}\in\Omega, \lim_{t\rightarrow \infty}X^t\rightarrow X,\lim_{\lambda_t\rightarrow \infty}\lambda_t(X^t-X) = U\},
	\end{equation*}
	and 
	\begin{equation*}
		\mathcal{N}_\Omega(X) = \{V\in\mathbb{R}^{n\times p}: \langle U,V\rangle\leq 0, ~\forall U\in \mathcal{T}_\Omega(X)\}.
	\end{equation*}
\end{definition}

It follows from \cite{chen2022solution} that the normal cone to the sparsity set $\mathcal{C}$ admits the following explicit expression 
\begin{equation}\label{eq:Ns}
	\mathcal{N}_{\mathcal{C}}(X) = \begin{cases}
		\{V: V_{j.} = 0, \forall j\in\mathbb{T}_s(X)\}, & \|X\|_{2,0} = s,\\
		\{0\},	& \|X\|_{2,0}< s,
	\end{cases}
\end{equation}
where $\mathbb{T}_s(X) = \{i\in\{1, \ldots, n\}: \|X_{i.}\|_2\neq 0\}$.

Before ending this section, we recall the notion of $r$-smoothness used in the convergence analysis.
\begin{definition}[$r$-smoothness, \cite{beck2017first}]
	A function $f: \mathbb{R}^{n\times p}\rightarrow \mathbb{R}$ is said to be  $r$-smooth over $\Omega$ if it is differentiable over $\Omega$ and there exists $r>0$ such that
	\begin{equation*}
		\|\nabla f(Y) - \nabla f(X)\|_\textrm{F}\leq r\|Y-X\|_\textrm{F}, ~~\forall X,Y\in\Omega.
	\end{equation*}
\end{definition}

The $r$-smoothness condition is standard in nonconvex optimization. Clearly, if $f$ is $r_1$-smooth, then $f$ is also $r_2$-smooth for any $r_2\geq r_1$.  
For an $r$-smooth function $f$, the following descent-type inequality holds
\begin{equation*}\label{eq_l_des}
	f(Y)\leq f(X) + \langle\nabla f(X), Y-X\rangle + \frac{r}{2}\|Y-X\|_\textrm{F}^2.
\end{equation*}

\section{Model and Optimality Conditions}\label{sec_mod}

This section first systematically describes the proposed parallel $\ell_{2,0}$ row-sparse constrained subspace clustering model, abbreviated as PRSSC. Subsequently, it thoroughly analyzes the optimality conditions of the proposed model, laying the theoretical foundation for algorithm design.

\subsection{Model Formulation}

Large-scale high-dimensional data pose substantial challenges to centralized subspace clustering methods, including prohibitive computational cost, excessive storage requirements, and difficulty in preserving both sparsity and global consistency.  Parallel computing offers a natural remedy by distributing the computational workload across multiple agents. Nevertheless, parallel subspace clustering still faces two key issues: maintaining global consistency under heterogeneous local data distributions and exploiting structured sparsity to enhance interpretability within parallel architectures. To address these issues, we propose a parallel $\ell_{2,0}$ row-sparse constrained subspace clustering model
\begin{equation}\label{PRSSC}
	\begin{aligned}
		\min_{X_i\in \mathbb{R}^{m\times n_i}}~ &\sum_{i=1}^d \frac{1}{2}\| Z_i-DX_i \|_F^{2}+\frac{\lambda}{2}\| X_i \|_F^{2}\\
		\rm{s.t.}\qquad & \|X_i\|_{2,0}\leq s, ~~i\in [d]:=\{1,2, \ldots, d\},
	\end{aligned}
\end{equation}
where $Z=[Z_1, Z_2, \ldots, Z_d]\in \mathbb{R}^{p\times n}$ denotes the full dataset with $n$ samples, $Z_i\in \mathbb{R}^{p\times n_i}$ is the local dataset stored on the $i$-th agent, and  $\sum_{i=1}^d n_i=n$. $D\in \mathbb{R}^{p\times m}$ is a shared dictionary, $X_i\in \mathbb{R}^{m\times n_i}$ is the coefficient matrix associated with $Z_i$, and $\lambda \geq 0$ is the tuning parameter. 
The key idea of \eqref{PRSSC} is to leverage the Frobenius norm regularization to ensure data reconstruction capability, while imposing the $\ell_{2,0}$ sparsity constraint to enforce row-wise sparsity. This combination enhances the interpretability and generalization, while enabling efficient computation in parallel computing environments.

The PRSSC model \eqref{PRSSC} inherits the self-representation ideas of SSC \cite{Elhamifar2013}, LRR \cite{Liu2013lrr}, and LSR \cite{Lu2012}, but differs in both the choice of regularization and computational framework. 
SSC enforces elementwise sparsity via the $\ell_1$ norm, whereas PRSSC adopts a stricter row-wise sparsity constraint via $\ell_{2,0}$ norm, yielding more structured and interpretable subspace representations. 
LRR exploits low-rank structure to capture global subspace information, whereas PRSSC enforces row sparsity on each local block, which is more suitable for distributed data. 
When $s=n_i$, the sparsity constraint becomes inactive and \eqref{PRSSC} reduces to the LSR model; in this sense, PRSSC generalizes LSR by enabling an explicit and tunable level of row sparsity.  
Moreover, unlike the traditional methods that construct the dictionary directly from the raw data and are therefore difficult to parallelize, PRSSC employs a predefined dictionary $D$, which significantly facilitates parallel computation and global consistency across agents, making it more suitable for large-scale data scenarios.

\subsection{Optimality Conditions}
Building on the proposed model, we now establish comprehensive optimality conditions for PRSSC by characterizing the equivalence relationships between Karush-Kuhn-Tucker (KKT) points, stationary points, and local minimizers. This provides critical insights into solution behavior and algorithm design.

To better handle the nonconvexity induced by the $\ell_{2,0}$ constraint, we introduce auxiliary variables $\{Y_i\}$ and then equivalently reformulate \eqref{PRSSC} as follows
\begin{equation}\label{eq_PRSSC}
	\begin{aligned}
		\min_{Y_i, X_i\in \mathbb{R}^{m\times n_i}}~ &\sum_{i=1}^d \frac{1}{2}\| Z_i-DX_i \|_F^{2}+\frac{\lambda}{2}\| X_i \|_F^{2}\\
		{s.t.}\quad\quad~~&\|Y_i\|_{2,0}\leq s, ~~Y_i = X_i, i\in [d].
	\end{aligned}
\end{equation}
For convenience, denote $f(X_i) := \frac{1}{2}\| Z_i-DX_i \|_F^{2}+\frac{\lambda}{2}\| X_i \|_F^{2}$. It is easy to verify that $f(X_i)$ is a strongly convex and $r$-smoothness function with $r = \|D^{\top}D\| + \lambda$. Furthermore, the Lagrangian function for the optimization problem \eqref{eq_PRSSC} is given by
\begin{equation}\label{PRSSC_lag}
	\begin{aligned}
		\mathcal{L}(\{Y_i\}, \{X_i\}; \{\Lambda_i\}):= \sum_{i=1}^d \mathcal{L}_i(Y_i, X_i; \Lambda_i),
	\end{aligned}
\end{equation}
where $\Lambda_i \in \mathbb{R}^{m\times n_i}$ is the Lagrangian multiplier, and
\begin{equation*}\label{PRSSC_lag1}
	\begin{aligned}
		\mathcal{L}_i(Y_i, X_i; \Lambda_i):= f(X_i)-\langle \Lambda_i, X_i - Y_i\rangle,
	\end{aligned}
\end{equation*}

Based on the above Lagrange function, the KKT points of \eqref{eq_PRSSC} can be defined as follows.
\begin{definition}\label{def_PRSSC_KKT}
	Let $(\{Y_i^*\}, \{X_i^*\}, \{\Lambda_i^*\})\in \mathcal{M}:= (\{\mathcal{C}_i\} \times \{\mathbb{R}^{m\times n_i}\} \times \{\mathbb{R}^{m\times n_i}\})$ be a KKT point of \eqref{eq_PRSSC} if the following conditions hold for any $i\in [d]$
	\begin{equation}\label{PRSSC_KKT}
		\begin{cases}
			0 \in \Lambda_i^* + \mathcal{N}_{\mathcal{C}_i}(Y_i^*),\\
			0 = \nabla f(X_i^*) - \Lambda_i^*, \\
			0 = X_i^* - Y_i^*.
		\end{cases}
	\end{equation}
\end{definition}
However, due to the non-convexity of the sparsity constraint $\mathcal{C}_i$, directly solving for its KKT points often faces problems of high computational complexity or convergence difficulties. To this end, we define the following stationary point, which can be efficiently obtained through a projection operator. 
\begin{definition}
	Let $(\{Y_i^*\}, \{X_i^*\}, \{\Lambda_i^*\})\in \mathcal{M}$ be a stationary point of \eqref{eq_PRSSC}, if for any $i\in [d]$, there exists $\alpha>0$ satisfying the following conditions
	\begin{equation}\label{PRSSC_optimal}
		\begin{cases}
			Y_i^*  = P_{\mathcal{C}_i} ( Y_i^* - \alpha \Lambda_i^*),\\
			0 = \nabla f(X_i^*) - \Lambda_i^*,\\
			0 = X_i^* - Y_i^*.
		\end{cases}
	\end{equation}
\end{definition}

The following lemma characterizes the properties of the stationary point defined by \eqref{PRSSC_optimal}.
\begin{lemma}\label{PRSSC_lemma1}
	For any $\alpha>0$, $(\{Y_i^*\}, \{X_i^*\}, \{\Lambda_i^*\})\in \mathcal{M}$ satisfies \eqref{PRSSC_optimal} if and only
	if for any $i\in [d]$, $\|Y_i^*\|_{2,0}\leq s$ and 
	\begin{equation}\label{eq:spe}
		\begin{cases}
			\nabla_j f(Y_i^*) =0, & j\in\mathbb{T}_{s}(Y_i, \alpha),\\
			\|\nabla_j f(Y_i^*)\|\leq \frac{1}{\alpha} M_s(Y_i^*), & j\notin\mathbb{T}_{s}(Y_i, \alpha),
		\end{cases}		
	\end{equation}
	where $\mathbb{T}_s(Y_i,\alpha)\subseteq[d]$ denotes the index set of the $s$ rows of $Y_i-\alpha\nabla f(Y_i)$ with the largest $\ell_2$-norms.
\end{lemma}

\begin{proof}
	$\eqref{PRSSC_optimal}\Rightarrow \eqref{eq:spe}$. Assume that $(\{Y_i^*\}, \{X_i^*\}, \{\Lambda_i^*\})$ satisfies \eqref{PRSSC_optimal}, then for any $i\in [d]$, it has
	\begin{equation*}
		\begin{cases}
			Y_i^* = P_{\mathcal{C}_i} ( Y_i^* - \alpha \Lambda_i^*),\\
			0 = \nabla f(X_i^*) - \Lambda_i^*, \\
			0 = X_i^* - Y_i^*.
		\end{cases}
	\end{equation*}
	Thus, the following equation holds
	\begin{equation*}
		\begin{aligned}
			Y_i^*  &= P_{\mathcal{C}_i} ( Y_i^* - \alpha \Lambda_i^*) \\
			& = P_{\mathcal{C}_i} ( Y_i^* - \alpha \nabla f(Y_i^*)).
		\end{aligned}
	\end{equation*}
	From \eqref{eq:ps} and \eqref{eq:ps2}, it derives that the $j$ -th row of $P_{\mathcal{C}_i} ( Y_i^* - \alpha \nabla f(Y_i^*))$ is either $(Y_i^*)_{j,:} - \alpha \nabla_j f(Y_i^*)$ or equal to 0. Since $(Y_i^*)_{j,:}= P_{\mathcal{C}_i} ( (Y_i^*)_{j,:} - \alpha \nabla_j f(Y_i^*))$, if $j\in\mathbb{T}_s(Y_i^*,\alpha)$, then the following holds
	\begin{equation*}
		(Y_i^*)^*_{j,:} = (Y_i^*)_{j,:} +  \alpha \nabla_j f(Y_i^*),
	\end{equation*}
	which means $\nabla_j f(Y_i^*) = 0$. Furthermore, if $j\notin\mathbb{T}_s(Y_i^*,\alpha)$, then
	\begin{equation*}
		\| (Y_i^*)^*_{j,:} - \alpha \nabla_j f(Y_i^*)\|\leq  M_s(Y_i^*).
	\end{equation*}
	This, combined with $(Y_i^*)^*_{j,:} = 0$, implies $\|\nabla_j f(Y_i^*)\|\leq \frac{1}{\alpha}  M_s(Y_i^*)$. Therefore, it concludes that \eqref{eq:spe} holds.	
	
	$\eqref{eq:spe}\Rightarrow \eqref{PRSSC_optimal}$.  Assume that $Y_i^*\in\mathcal{C}_i$ satisfies \eqref{eq:spe}, we discuss the proof in the following two cases. On the one hand, if $\|Y_i^*\|_{2,0}< s$, then $M_s(Y_i^*) = 0$. This combined with \eqref{eq:spe} gives  $\nabla_j f(Y_i^*) =0$.  Therefore, the following equation holds
	\begin{equation*}
		P_{\mathcal{C}_i} ( Y_i^* - \alpha \nabla f(Y_i^*)) =  P_{\mathcal{C}_i} (Y_i^*) = Y_i^*.
	\end{equation*}
	
	On the other hand, if  $\|Y_i^*\|_{2,0}= s$, it is easy to verify that $M_s(Y_i^*) \neq 0$ and $|\mathbb{T}_s(Y_i^*,\alpha)| = s$. According to \eqref{eq:spe}, it has
	\begin{equation*}
		\|(Y_i^*)_j - \alpha\nabla_j f(Y_i^*)\| = \begin{cases}
			\|(Y_i^*)_j\|, &  ~j\in\mathbb{T}_s(Y_i^*,\alpha),\\
			\leq M_s(Y_i^*), &  ~j\notin\mathbb{T}_s(Y_i^*,\alpha).
		\end{cases}		
	\end{equation*}
	Thus, $Y_i^* - \alpha\nabla f(Y_i^*)$ contains the $s$ rows with the largest $\ell_2$-norm among the rows containing $Y_i^*$, which means that $P_{\mathcal{C}_i} ( Y_i^* - \alpha \nabla f(Y_i^*)) =  Y_i^*$. Furthermore, taking $X_i^* = Y_i^*$ and $\Lambda_i^* = \nabla f(X_i^*)$, it immediately obtains \eqref{PRSSC_optimal}. The proof is complete.
\end{proof}

Lemma \ref{PRSSC_lemma1} provides an explicit characterization of stationary points under the sparsity constraint. In particular, if  $(\{Y_i^*\}, \{X_i^*\}, \{\Lambda_i^*\})\in \mathcal{M}$ is a stationary point of  \eqref{eq_PRSSC}, then
\begin{equation*}
	X_i^* = P_{\mathcal{C}_i} ( X_i^* - \alpha \nabla f(X_i^*)).
\end{equation*}
This characterization is consistent with the equivalence between \eqref{PRSSC} and \eqref{eq_PRSSC}.

Since $f$ is $r$-smoothness function, the following lemma can be proven.
\begin{lemma}\label{PRSSC_lemma2}
	Assume that $0<\alpha<r^{-1}$. For any $Y_i \in \mathcal{C}_i$ and $U_i$ satisfying
	\begin{equation}\label{eq_lemm2_1}
		U_i \in P_{\mathcal{C}_i} (Y_i - \alpha \nabla f(Y_i)),
	\end{equation}
	it has
	\begin{equation}\label{eq_lemm2_2}
		f(Y_i) - f(U_i) \geq \frac{1 - \alpha r}{2\alpha} \| Y_i - U_i \|^2.
	\end{equation}
\end{lemma}
\begin{proof}
	\eqref{eq_lemm2_1} can be equivalently written as
	\begin{equation}\label{eq_lemm2_3}
		U_i \in \underset{V_i \in \mathcal{C}_i}{\arg\min}~ \| V_i - (Y_i - \alpha \nabla f(Y_i)) \|_F^2.
	\end{equation}
	By the fact
	\begin{equation*}
		\begin{aligned}
			h_{\alpha}(V_i, Y_i) & := f(Y_i) + \langle \nabla f(Y_i), V_i - Y_i \rangle + \frac{1}{2\alpha} \| V_i - Y_i \|_F^2\\
			& = \frac{1}{2\alpha}\| V_i - (Y_i - \alpha \nabla f(Y_i)) \|_F^2 + \underbrace{f(Y_i) - \frac{\alpha}{2}\|\nabla f(Y_i)\|_F^2}_{\text{a constant w.r.t.}~ V_i ~\text{}},
		\end{aligned}
	\end{equation*}
	Therefore, \eqref{eq_lemm2_3} is equivalent to
	\begin{equation*}
		U_i \in \underset{V_i \in \mathcal{C}_i}{\arg\min}~ h_{\alpha}(V_i, Y_i).
	\end{equation*}
	Since $Y_i \in \mathcal{C}_i$ and $U_i$ is a global minimizer of $h_{\alpha}(V_i, Y_i)$ over $\mathcal{C}_i$, it follows from the optimality of $U_i$ that
	\begin{equation}\label{eq_lemm2_4}
		h_{\alpha}(U_i, Y_i) \leq h_{\alpha}(Y_i, Y_i) = f(Y_i).
	\end{equation}
	It follows from the $r$-smoothness of $f$ that
	\begin{equation}\label{eq_lemm2_5}
		f(Y_i) - f(U_i)\geq f(Y_i)-h_{1/r}(U_i, Y_i),
	\end{equation}
	Furthermore, the following equation holds true
	\begin{equation*}
		h_{1/r}(U_i, Y_i) = h_{\alpha}(U_i, Y_i) - \frac{1-\alpha r}{2\alpha}\| U_i - Y_i \|_F^2,
	\end{equation*}
	The inequality \eqref{eq_lemm2_2} is immediately obtained by combining the above equation with \eqref{eq_lemm2_4} and \eqref{eq_lemm2_5}.
\end{proof}

Lemma \ref{PRSSC_lemma2} establishes the sufficient descent property of the projected gradient step under an appropriate stepsize condition. Based on the above results, we further investigate the relationships between local minimizers, KKT points, and stationary points of \eqref{eq_PRSSC}, as presented in the following theorem.

\begin{theorem}\label{PRSSC_th2}
	Let $(\{Y_i^*\}, \{X_i^*\})$ be a local minimizer of problem \eqref{eq_PRSSC}, and $0<\alpha< r^{-1}$. Then, there exists $\Lambda_i^*\in \mathbb{R}^{m\times n_i}~(i \in [d])$ such that
	\begin{itemize}
		\item[(a)] $(\{Y_i^*\}, \{X_i^*\}, \{\Lambda_i^*\})$ is a KKT point;
		\item[(b)] $(\{Y_i^*\}, \{X_i^*\}, \{\Lambda_i^*\})$ is a stationary point, and $P_{\mathcal{C}_i} ( Y_i^* - \alpha \nabla f(Y_i^*))$ is a singleton set.
	\end{itemize}
\end{theorem}
\begin{proof}
	(a) Let $(\{Y_i^*\}, \{X_i^*\})$ be a local minimizer of \eqref{eq_PRSSC}, then  $Y_i^*$ must be a local minimizer of \eqref{PRSSC} by the equivalence of \eqref{PRSSC} and \eqref{eq_PRSSC}. Since $f$ is a continuously differentiable strongly convex function, according to Theorem 6.12 in \cite{rockafellar2009variational}, it has
	\begin{equation*}
		-\nabla f(Y_i^*)\in \mathcal{N}_{\mathcal{C}_i}(Y_i^*),
	\end{equation*}
	where $\mathcal{N}_{\mathcal{C}_i}(Y_i^*)$ is the normal cone of  $\mathcal{C}_i$ at $Y_i^*$ as defined in \eqref{eq:Ns}. Furthermore, by taking $X_i^* = Y_i^*$ and $\Lambda_i^* = \nabla f(X_i^*)$, the conclusion (a) immediately follows.

	(b) Proof by contradiction. Assume that there exists a matrix $U_i\in\mathcal C_i$ with $U_i\neq Y_i$ such that
	\begin{equation*}
		U_i \in P_{\mathcal{C}_i} ( Y_i^* - \alpha \nabla f(Y_i^*)).
	\end{equation*}
	Since $Y_i^*\in\mathcal C_i$, $U_i\in\mathcal C_i$, and $0<\alpha<r^{-1}$, it follows from Lemma \ref{PRSSC_lemma2} that
	\begin{equation*}
		f(Y_i^*) - f(U_i) \geq \frac{1-\alpha r}{2\alpha} \|Y_i^*-U_i\|_F^2,
	\end{equation*}
	This contradicts the optimality of $Y_i^*$. Therefore, $P_{\mathcal{C}_i} ( Y_i^* - \alpha \nabla f(Y_i^*))$ is a singleton set. Finally, setting $X_i^* = Y_i^*$ and $\Lambda_i^* = \nabla f(X_i^*)$ immediately yields the desired conclusion.
\end{proof}

The above theorem shows that a KKT point and a stationary point can be directly derived from a local minimizer. Building on this result, the following theorem further explores the interconnections between KKT points,  stationary points and local minimizers.
\begin{theorem}\label{PRSSC_th1}
	For any $\alpha>0$ and $(\{Y_i^*\}, \{X_i^*\}, \{\Lambda_i^*\})\in\mathcal{M}$, the following assertions hold.
	\begin{itemize}
		\item[(a)] When $\|Y_i^*\|_{2,0}= s$: If $(\{Y_i^*\}, \{X_i^*\}, \{\Lambda_i^*\})$ is a stationary point of \eqref{eq_PRSSC}, then it is a KKT point.
		\item[(b)] When $\|Y_i^*\|_{2,0}< s$:  $(\{Y_i^*\}, \{X_i^*\}, \{\Lambda_i^*\})$ is a stationary point of \eqref{eq_PRSSC} if and only if it is a KKT point.
		\item[(c)] If  $(\{Y_i^*\}, \{X_i^*\}, \{\Lambda_i^*\})$ is a stationary point of \eqref{eq_PRSSC}, then $(\{Y_i^*\}, \{X_i^*\}\})$ is a strict local minimizer of \eqref{eq_PRSSC}.
	\end{itemize}
\end{theorem}
\begin{proof}
	(a) If $\|Y^*\|_{2,0}=s$, then according to Lemma \ref{PRSSC_lemma1}, it has
	\begin{equation*}
		\begin{cases}
			(\Lambda_i^*)_{j,:} =0, & j\in\mathbb{T}_s(Y_i^*,\alpha),\\
			\|(\Lambda_i^*)_{j,:}\|\leq \frac{1}{\alpha} M_s(Y_i^*), & j\notin\mathbb{T}_s(Y_i^*,\alpha).
		\end{cases}		
	\end{equation*}
	Combining the expression for $\mathcal{N}_{\mathcal{C}_i}(Y_i^*)$ given in \eqref{eq:Ns} with the condition $\alpha > 0$, we obtain
	\begin{equation*}
		-  \Lambda_i^* \in \mathcal{N}_{\mathcal{C}_i}(Y_i^*).
	\end{equation*}
	Moreover, by the definition of the stationary point, it has $0 = \nabla f(X_i^*) - \Lambda_i^*$ and $0 = X_i^* - Y_i^*$ for any $i \in [d]$. 
	Therefore, in this case, $(\{Y_i^*\}, \{X_i^*\}, \{\Lambda_i^*\})$ must be a KKT point.
	
	(b) If $\|Y_i^*\|_{2,0}<s$,  it follows from Lemma \ref{PRSSC_lemma1} that $Y_i^* = P_{\mathcal{C}_i} ( Y_i^* - \alpha \Lambda_i^*))$ is equivalent to
	\begin{equation*}
		\Lambda_i^* = 0.
	\end{equation*}
	Since $\mathcal{N}_{\mathcal{C}_i}(Y_i^*) = 0$,  the first equation in \eqref{PRSSC_KKT} is equivalent to
	\begin{equation*}
		\Lambda_i^* = 0.
	\end{equation*}
	Thus, combining the last two equations in \eqref{PRSSC_optimal}, we can immediately obtain the equivalence between the stationary point and the KKT point in \eqref{eq_PRSSC}.
	
	(c) If $(\{Y_i^*\}, \{X_i^*\}, \{\Lambda_i^*\})$ is a stationary point of \eqref{eq_PRSSC}, it follows from Lemma \ref{PRSSC_lemma1} that
	\begin{equation*}
		\begin{cases}
			\nabla_j f(Y_i^*) =0, & j\in\mathbb{T}_{s}(Y_i, \alpha),\\
			\|\nabla_j f(Y_i^*)\|\leq \frac{1}{\alpha} M_s(Y_i^*), & j\notin\mathbb{T}_{s}(Y_i, \alpha).
		\end{cases}		
	\end{equation*}
	This combines with the definition of a tangent cone that gives $U_{j,:} = 0, ~~ j \notin \mathbb{T}_s(Y_i, \alpha)$ for any $ U \in T_{\mathcal{C}_i}(Y_i^*)$.  Hence, for any $ U \in T_{\mathcal{C}_i}(Y_i^*)\setminus \{0\}$, the following equation holds
	\begin{equation*}
		U^{\top} \nabla f(Y_i^*) = 0.
	\end{equation*}
	Furthermore, for any small $\gamma > 0$ and $U\in T_{\mathcal{C}_i}(Y_i^*)\setminus \{0\}$, it has
	\begin{equation*}
		\begin{aligned}
			f(Y_i^* + \gamma U) & = f(Y_i^*) + \gamma \text{tr}\left(U^{\top} \nabla f(Y_i^*)\right) + \frac{\gamma^2}{2} \text{tr}\left(U^{\top} \nabla^2 f(Y_i^*) U\right) + o(\gamma^2)\\
			& = f(Y_i^*) + \frac{\gamma^2}{2} \text{tr}\left(U^{\top} \nabla^2 f(Y_i^*) U\right) + o(\gamma^2)\\
			&> f(Y_i^*).
		\end{aligned}
	\end{equation*}
	The last inequality is due to the fact that $f$ is a strongly convex function. This leads to the desired result.
\end{proof}

\section{Optimization Algorithms}\label{alg}
This section first designs an optimization algorithm based on the Newton augmented Lagrange method to solve the proposed PRSSC model and strictly proves the convergence of the algorithm. Subsequently, for the dictionary initialization problem in parallel computing scenarios, a support point-based dictionary initialization strategy is proposed, which can effectively improve the computing efficiency and clustering performance of the algorithm.

\subsection{Newton Augmented Lagrange Algorithm}

The augmented Lagrangian function for the optimization problem \eqref{eq_PRSSC} is
\begin{equation}\label{PRSSC_alag}
	\begin{aligned}
		\mathcal{L}_{\boldsymbol{\beta}}(\{Y_i\}, \{X_i\}; \{\Lambda_i\}):= \sum_{i=1}^d \mathcal{L}_i(Y_i, X_i; \Lambda_i),
	\end{aligned}
\end{equation}
where $\boldsymbol{\beta} = (\beta_1, \ldots, \beta_d)^\top$ is a given parameter, and
\begin{equation*}\label{PRSSC_alag1}
	\begin{aligned}
		\mathcal{L}_i(Y_i, X_i; \Lambda_i):= f(X_i)-\langle \Lambda_i, X_i - Y_i\rangle + \frac{\beta_i}{2} \|X_i - Y_i\|_F^2.
	\end{aligned}
\end{equation*}
Since \eqref{eq_PRSSC} is a two-block separable optimization problem, the following alternating direction multiplier method can be used to solve it
\begin{numcases}{}
	Y_i^{k+1} = \mathop{\arg\min}\limits_{Y_i\in \mathcal{C}_i}~\mathcal{L}_{\boldsymbol{\beta}}(\{Y_i\}, \{X_i^k\}; \{\Lambda_i^k\}), \label{PRSSC_y}\\
	X_i^{k+1} =  \mathop{\arg\min}\limits_{X_i\in \mathbb{R}^{m\times n_i}}~\mathcal{L}_{\boldsymbol{\beta}}(\{Y_i^{k+1}\}, \{X_i\}; \{\Lambda_i^k\}), ~~~\label{PRSSC_x}\\
	\Lambda_i^{k+1} = \Lambda_i^k - \beta_i (X_i^{k+1} - Y_i^{k+1}). \label{PRSSC_lambda}
\end{numcases}
Next, let's discuss how to solve \eqref{PRSSC_y} and \eqref{PRSSC_x}.

\subsubsection{Solution to the $Y_i$-Subproblem}

When $X_i$ and $\Lambda_i$ are fixed, \eqref{PRSSC_y} can be converted to
\begin{equation}\label{PRSSC_yy}
	\begin{aligned}
		\min_{Y_i \in \mathcal{C}_i}~ &h(Y_i):= \frac{\beta_i}{2} \|X_i^k - Y_i - \Lambda_i^k/\beta_i\|_F^2\\
		\rm{s.t.}~~~&\|Y_i\|_{2,0}\leq s.
	\end{aligned}
\end{equation}
It is obvious that it is hard to directly write out the explicit solution of the above equation. Furthermore, for the function $h(Y_i)$, its gradient is
\begin{equation*}\label{gra-x}
	\nabla h(Y_i) = - \beta_i (X_i ^k - Y_i - \Lambda_i^k/\beta_i),
\end{equation*}
and Hessian matrix is
\begin{equation*}\label{hessian-x}
	\nabla^2 h(Y_i) =  \beta_i I_{mn_i}.
\end{equation*}

Let $\mathbb{T}_{s}(Y, \alpha)$ denote the index set of the $s$-th major component of $Y-\alpha \nabla h(Y)$, where $\alpha$ is the step size. For any given $\textrm{T}\in\mathbb{T}_{s}(Y_i, \alpha)$, it follow from \cite{zhou2022computing} that
\begin{equation}
	\begin{aligned}
		O& = Y_i - P_{\mathcal{C}_i} ( Y_i - \alpha \nabla h(Y_i))\\
		& = \left(\begin{matrix} (Y_i)_\textrm{T}  \\  (Y_i)_{\overline{\textrm{T}}} \end{matrix}\right) - \left(\begin{matrix} (Y_i)_\textrm{T}-\alpha (\nabla h(Y_i))_{\textrm{T}} \\  \tilde{O} \end{matrix}\right)  \\
		& = \left(\begin{matrix} \alpha (\nabla h(Y_i))_{\textrm{T}}  \\  (Y_i)_{\overline{\textrm{T}}} \end{matrix}\right),
	\end{aligned}
\end{equation}
where $O$ and $\tilde{O}$ represent the matrix of all zeros with the corresponding dimension, and $\overline{\textrm{T}}$ is the complementary set of $\textrm{T}$. It then has the following nonlinear equation
\begin{equation}\label{F-function}
	H(Y_i;\textrm{T}):=\left(
	\begin{array}{c}
		(\nabla h(Y_i))_{\textrm{T}} \\
		(Y_i)_{\overline{\textrm{T}}}
	\end{array}
	\right)=O.
\end{equation}
Consequently, once the set $\textrm{T}$ is determined, $H(Y_i;\textrm{T})$ is differentiable with respect to $Y_i$, and the solution to \eqref{PRSSC_yy} can be obtained by solving \eqref{F-function}.

Next, an improved Newton algorithm is used to solve \eqref{F-function}. Specifically, the Newton direction $N_i^k$ is first determined by solving the following equation
\begin{equation}\label{D-func}
	\nabla H(Y_i^k; \textrm{T}^k) \textrm{vec}(N_i^k)=-\textrm{vec}(H(Y_i^k; \textrm{T}^k)),
\end{equation}
where $\textrm{vec}(N_i^k)$ is the vector obtained by arranging the matrix $N_i^k$ column by column, while $\nabla H(Y_i^k; \textrm{T}^k)$ is the Jacobian matrix of $H(Y_i; \textrm{T}^k)$ at $Y_i^k$, i.e.,
\begin{equation}\label{Jac}
	\nabla H(Y_i^k; \textrm{T}^k)=\left[
	\begin{array}{cc}
		(\nabla^2 h(Y_i^k))_{\textrm{T}^k \textrm{T}^k} &(\nabla^2 h(Y_i^k))_{\textrm{T}^k \overline{\textrm{T}}^k}  \\
		O  &I_{(m-s)n_i}\\
	\end{array}	\right].
\end{equation}
Without loss of generality, let $N_i^k = ( (N_i^k)_{\textrm{T}^k}, (N_i^k)_{\overline{\textrm{T}}^k})^\top$, it is easy to obtain
\begin{equation}\label{eq:D1}
	(\nabla^2 h(Y_i^k))_{\textrm{T}^k \textrm{T}^k} \textrm{vec}((N_i^k)_{\textrm{T}^k})  =(\nabla^2 h(Y_i^k))_{\textrm{T}^k \overline{\textrm{T}}^k}\textrm{vec}((Y_i^k)_{\overline{\textrm{T}}^k})-\textrm{vec}((\nabla h(Y_i^k))_{\textrm{T}^k}),
\end{equation}
and 
\begin{equation}\label{eq:D2}
	(N_i^k)_{\overline{\textrm{T}}^k} = -(Y_i^k)_{\overline{\textrm{T}}^k}.
\end{equation}
This means that we only need to solve the linear equation system \eqref{eq:D1} containing $sn_i$ equations with $sn_i$ variables. 
However, the non-singularity of the $(\nabla^2 h(Y_i^k))_{\textrm{T}^k \textrm{T}^k}$ is not guaranteed for any $k$. In other words, equation \eqref{eq:D1} may be unsolvable. In this case, one can simply use the negative gradient direction as the search direction, i.e., $(N_i^k)_{{\textrm{T}}^k} = -(\nabla h(Y_i^k))_{\textrm{T}^k}$.
Then, once $N_i^k$ is determined, a natural idea is to update $Y_i$ directly through $Y_i^{k+1}=Y_i^k+\eta^k N_i^k$. However, the resulting $Y_i^{k+1}$ may not be a feasible solution to the original problem. To address this issue, we can modify it to $Y_i^{k+1}=Y_i^k(\eta^k)$, where
\begin{equation}
	\begin{aligned}
		Y_i^k(\eta^k): = \left(\begin{matrix}
			(Y_i^k)_{\textrm{T}^k}+\eta^k (N_i^k)_{\textrm{T}^k}\\ O
		\end{matrix}\right),\\
	\end{aligned}
\end{equation}
and $\eta^k$ is selected using the Amijio line search strategy.

\subsubsection{Solution to the $X_i$-Subproblem}

When $Y_i$ and $\Lambda_i$ are fixed, \eqref{PRSSC_x} can be transformed into
\begin{equation}\label{sub-x}
	\min_{X_i\in \mathbb{R}^{n\times p}}~\frac{1}{2}\| Z_i-DX_i \|_F^{2}+\frac{\lambda}{2}\| X_i \|_F^{2} +\frac{\beta_i}{2}\|X_i - Y_i^{k+1} - \Lambda_i^k/\beta_i\|_F^2.
\end{equation}
This is clearly a strongly convex problem, whose first-order optimality conditions are
\begin{equation}\label{PRSSC_first-x}
	0 = -D^{\top}(Z_i-DX_i) + \lambda X_i + \beta_i (X_i - Y_i^{k+1}) - \Lambda_i^k.
\end{equation}
Therefore, the explicit solution for $X_i^{k+1}$ is
\begin{equation}\label{PRSSC_x1}
	X_i^{k+1} = [D^{\top}D + (\lambda+\beta_i)I]^{-1}( D^{\top}Z_i+ \beta_i Y_i^{k+1} + \Lambda_i^k).
\end{equation}

In summary, the overall algorithmic framework for solving problem \eqref{eq_PRSSC} can be summarized in Algorithm \ref{PRSSC_admm}, where lines 5-8 are the improved Newton method for solving the $Y_i$ subproblem \eqref{PRSSC_yy}.
\begin{algorithm}[t]
	\SetAlgoLined
	\textbf{Input:} Given a dataset $Z$, parameters $\boldsymbol{\beta}, \mu, \gamma, \eta>0$, $b \in(0,1)$, $\sigma\in(0,1/2)$, and sparsity $s$.\\
	\textbf{Initialize:} $\{Y_i^0\}, \{X_i^0\}, \{\Lambda_i^0\}$, $\textrm{T}^0\in \mathbb{T}_{s}(Y^0, \eta)$.\\
	\For{$i\in [d]$ in parallel}{
		\For{$k=0,1,\ldots$ }{
			\While{ not converged }{
				Update the search direction $N_i^k$ by \eqref{eq:D1} and \eqref{eq:D2}, if
				\begin{equation*}
					\langle (\nabla h(Y_i^k))_{\textrm{T}^k}, (N_i^k)_{{\textrm{T}}^k}\rangle \leq -\gamma \|(N_i^k)_{{\textrm{T}}^k}\|_F^2 + \|(Y_i^k)_{\overline{\textrm{T}}}\|_F^2/(4\eta).
				\end{equation*}
				Otherwise, update $N_i^k$ by
				\begin{equation*}
					(N_i^k)_{{\textrm{T}}^k} = -(\nabla h(Y_i^k))_{\textrm{T}^k}, (N_i^k)_{\overline{\textrm{T}}^k} = -(Y_i^k)_{\overline{\textrm{T}}^k}.
				\end{equation*}	\\
				Update $Y_i^{k+1}=Y_i^k(\eta^k)$ with $\eta^k := b^c$, where $c$ is the smallest integer such that
				\begin{equation*}
					h(Y_i^k+\eta^k N_i^k)\leq h(Y_i^k) + \sigma b^c \langle \nabla h(Y_i^k), N_i^k\rangle.
				\end{equation*}
			}
			Update $X_i^{k+1}$ by \eqref{PRSSC_x1}.\\
			Update $\Lambda_i^{k+1}$ by
			\begin{equation*}
				\Lambda_i^{k+1} = \Lambda_i^k - \beta_i (X_i^{k+1} - Y_i^{k+1}).
			\end{equation*}
		}
	}
	\caption{ADMM algorithm for solving \eqref{eq_PRSSC}}\label{PRSSC_admm}
\end{algorithm}

\subsubsection{Convergence Analysis}

We now analyze the convergence of the Algorithm \ref{PRSSC_admm}. Before analyzing the convergence, we first introduce the following two key lemmas, which are essential for proving convergence.
\begin{lemma}[Sufficient descent lemma]\label{PRSSC_nonincreasing}
	Let $\{(\{Y_i^k\}, \{X_i^k\}; \{\Lambda_i^k\})\}$ be the sequence generated by Algorithm \ref{PRSSC_admm} and $\boldsymbol{\beta} \geq  \frac{\sqrt{\lambda_1^2+8r^2}-\lambda_1}{2}$  with $r = \|D^{\top}D\| + \lambda$ and $\lambda_1 = \lambda_{\min}(D^\top D)$. Then the generated augmented Lagrangian sequence is nonincreasing and satisfies
	\begin{equation}\label{PRSSC_decrea}
		\mathcal{L}_{\boldsymbol{\beta}}(\{Y_i^{k+1}\},\{X_i^{k+1}\}; \{\Lambda_i^{k+1}\})-\mathcal{L}_{\boldsymbol{\beta}}(\{Y_i^k\},\{X_i^k\}; \{\Lambda_i^k\}) \leq \sum_{i=1}^d\left(\frac{r^2}{\beta_i}-\frac{\lambda_1+\beta_i}{2}\right)\|X_i^{k+1}-X_i^k\|_F^2.
	\end{equation}
\end{lemma}
\begin{proof}
	It follows from \eqref{PRSSC_lag} and \eqref{PRSSC_lambda} that
	\begin{align}
		&\mathcal{L}_{\boldsymbol{\beta}}(\{Y_i^{k+1}\},\{X_i^{k+1}\}; \{\Lambda_i^{k+1}\})-\mathcal{L}_{\boldsymbol{\beta}}(Y_i^{k+1},\{X_i^{k+1}\}; \{\Lambda_i^k\}) \nonumber\\
		&=-\sum_{i=1}^d \langle \Lambda_i^{k+1}-\Lambda_i^k, X_i^{k+1}-Y_i^{k+1}\rangle \nonumber\\
		&=\sum_{i=1}^d \frac{1}{\beta_i}\|\Lambda_i^{k+1}-\Lambda_i^k\|_F^2.\label{PRSSC_eq1}
	\end{align}
	Furthermore, from \eqref{PRSSC_first-x} and \eqref{PRSSC_lambda}, it has
	\begin{equation}\label{PRSSC_eq0}
		\begin{aligned}
			0 &= \nabla f_i(X_i^{k+1}) + \beta_i (X_i^{k+1} - Y_i^{k+1}) - \Lambda_i^k\\
			&= \nabla f_i(X_i^{k+1})- \Lambda_i^{k+1},
		\end{aligned}
	\end{equation}
	which derives $\Lambda_i^{k+1}=\nabla f(X_i^{k+1})$. Thus, we can get
	\begin{equation}\label{PRSSC_eq2}
		\begin{aligned}
			\|\Lambda_i^{k+1}-\Lambda_i^k\|_F &= \|\nabla f_i(X_i^{k+1})-\nabla f_i(X_i^k)\|_F\\
			&\leq r \|X_i^{k+1}-X_i^k\|_F,
		\end{aligned}
	\end{equation}
	where  $r = \|D^{\top}D\| + \lambda$ is the smoothness parameter of the function  $f$.
	
	Since $\mathcal{L}_i(Y_i^{k+1},X_i; \Lambda_i^{k})$ is a $(\lambda_1 + \beta_i)$-strongly convex function with respect to $X_i$, where $\lambda_1 = \lambda_{\min}(D^\top D)$. This implies that
	\begin{eqnarray}\label{PRSSC_eq3}
		\mathcal{L}_i(Y_i^{k+1},X_i^{k+1}; \Lambda_i^{k})-\mathcal{L}_i(Y_i^{k+1},X_i^k;\Lambda_i^{k}) \leq -\frac{\lambda_1 + \beta_i}{2}\|X_i^{k+1}-X_i^k\|_F^2.
	\end{eqnarray}
	
	Although $\mathcal{L}_{\boldsymbol{\beta}}(\{Y_i^k\},\{X_i^k\}; \{\Lambda_i^{k}\})$ is nonconvex with respect to $Y_i$, $Y_i^{k+1}$ is a local optimal solution. Therefore, the following inequation holds
	\begin{eqnarray}\label{PRSSC_eq4}
		\mathcal{L}_{\boldsymbol{\beta}}(\{Y_i^{k+1}\},\{X_i^k\}; \{\Lambda_i^{k}\})-\mathcal{L}_{\boldsymbol{\beta}}(\{Y_i^k\},\{X_i^k\}; \{\Lambda_i^{k}\})\leq 0.
	\end{eqnarray}
	From \eqref{PRSSC_eq1}-\eqref{PRSSC_eq4}, it is not hard to conclude that
	\begin{equation*}
		\mathcal{L}_{\boldsymbol{\beta}}(\{Y_i^{k+1}\},\{X_i^{k+1}\};\{\Lambda_i^{k+1}\})-\mathcal{L}_{\boldsymbol{\beta}}(\{Y_i^k\},\{X_i^k\}; \{\Lambda_i^k\}) \leq \sum_{i=1}^d\left(\frac{r^2}{\beta_i}-\frac{\lambda_1+\beta_i}{2}\right)\|X_i^{k+1}-X_i^k\|_F^2.
	\end{equation*}
	Hence, $\{\mathcal{L}_{\boldsymbol{\beta}}(\{Y_i^{k}\},\{X_i^k\}; \{\Lambda_i^k\})\}_{k=1}^\infty$ is nonincreasing for $\beta_i \geq  \frac{\sqrt{\lambda_1^2+8r^2}-\lambda_1}{2}~( \forall i\in[d])$. This yields the desired statement.
\end{proof}

Lemma \ref{PRSSC_nonincreasing} establishes the sufficient descent property of the augmented Lagrangian function under an appropriate penalty parameter condition. To further investigate the convergence behavior of the proposed algorithm, we next examine the boundedness and asymptotic properties of the generated sequence.

\begin{lemma}[Sequence boundedness]\label{PRSSC_bound}
	Let $\boldsymbol{\beta} \geq 2 r$. Then, the sequence $\{(\{Y_i^k\}, \{X_i^k\}; \{\Lambda_i^k\})\}$ generated by the algorithm \ref{PRSSC_admm} is bounded. Furthermore, for any $i \in [d]$, the following statement holds
	\begin{equation}
		\begin{cases}
			\lim\limits_{k\rightarrow \infty} \|Y_i^{k+1}-Y_i^k\|_F=0,\\
			\lim\limits_{k\rightarrow \infty} \|X_i^{k+1}-X_i^k\|_F=0,\\
			\lim\limits_{k\rightarrow \infty} \|\Lambda_i^{k+1}-\Lambda_i^k\|_F=0.
		\end{cases}
	\end{equation}
\end{lemma}
\begin{proof}
	Firstly, let's prove that $\{\{Y_i^k\}, \{X_i^k\}; \{\Lambda_i^k\})\}$ is bounded. It follows from the non-increasing property of  $\{\mathcal{L}_{\boldsymbol{\beta}}(\{Y_i^k\},\{X_i^k\}; \{\Lambda_i^k\})\}$  in Lemma \ref{PRSSC_nonincreasing} that gives
	\begin{equation}\label{PRSSC_bound_1}
		\begin{aligned}
			\mathcal{L}_{\boldsymbol{\beta}}(\{Y_i^1\},\{X_i^1\}; \{\Lambda_i^1\}) & \geq \mathcal{L}_{\boldsymbol{\beta}}(\{Y_i^{k-1}\},\{X_i^{k-1}\}; \{\Lambda_i^{k-1}\})\\
			&\geq \mathcal{L}_{\boldsymbol{\beta}}(\{Y_i^{k}\},\{X_i^k\}; \{\Lambda_i^k\})  + \sum_{i=1}^d\left(\frac{\lambda_1+\beta_i}{2}-\frac{r^2}{\beta_i}\right)\|X_i^{k}-X_i^{k-1}\|_F^2.
		\end{aligned}
	\end{equation}
	The last inequality follows from \eqref{PRSSC_decrea}. Furthermore, when $k>1$, the following result holds
	\begin{align}\label{PRSSC_Lk}
		&\mathcal{L}_{\boldsymbol{\beta}}(\{Y_i^k\},\{X_i^k\}; \{\Lambda_i^k\}) \nonumber\\
		&= \sum_{i=1}^d f(X_i^k) - \sum_{i=1}^d \frac{1}{2\beta_i}\|\nabla f(X_i^{k})\|_F^2	+  \sum_{i=1}^d \frac{\beta_i}{2} \|X_i^k - Y_i^k- \Lambda_i^k/\beta_i\|_F^2 \nonumber\\
		& = \sum_{i=1}^d \frac{1}{2}f(X_i^k) + \sum_{i=1}^d \frac{1}{2} f(X_i^k) - \sum_{i=1}^d  \frac{1}{4 r}\|\nabla f(X_i^{k})\|_F^2 \nonumber\\
		& \qquad\qquad +\sum_{i=1}^d \left(\frac{1}{4 r}-\frac{1}{2\beta_i}\right)\|\nabla f(X_i^{k})\|_F^2 +  \sum_{i=1}^d \frac{\beta_i}{2} \|X_i^k - Y_i^k- \Lambda_i^k/\beta_i\|_F^2	\nonumber\\
		& \geq \sum_{i=1}^d \frac{1}{2}f(X_i^k)  + \sum_{i=1}^d \frac{1}{2} f(X_i^k-\frac{1}{r}\nabla f(X_i^{k})) \nonumber\\
		& \qquad\qquad + \sum_{i=1}^d \left(\frac{1}{4 r}-\frac{1}{2\beta_i}\right)\|\nabla f(X_i^{k})\|_F^2  +  \sum_{i=1}^d \frac{\beta_i}{2} \|X_i^k - Y_i^k- \Lambda_i^k/\beta_i\|_F^2	\nonumber\\
		& \geq \sum_{i=1}^d \frac{1}{2}f(X_i^k)  + \sum_{i=1}^d \frac{1}{2} \inf_{X_i}f(X_i) \nonumber\\
		& \qquad\qquad + \sum_{i=1}^d \left(\frac{1}{4 r}-\frac{1}{2\beta_i}\right)\|\nabla f(X_i^{k})\|_F^2 +  \sum_{i=1}^d \frac{\beta_i}{2} \|X_i^k - Y_i^k- \Lambda_i^k/\beta_i\|_F^2,
	\end{align}
	where the first inequality stems from the smoothness of $f$. Therefore,  substituting \eqref{PRSSC_Lk} into \eqref{PRSSC_bound_1} yields
	\begin{equation*}
		\begin{aligned}
			&\mathcal{L}_{\boldsymbol{\beta}}(Y^1,\{X_i^1\}; \{\Lambda_i^1\}) - \sum_{i=1}^d \frac{1}{2} \inf_{X_i}f(X_i) 	\\
			& \geq \sum_{i=1}^d \left( \frac{1}{4} \| Z_i-DX_i^k \|_F^{2}+\frac{\lambda}{4}\| X_i^k \|_F^{2} + \left(\frac{1}{4 r}-\frac{1}{2\beta_i}\right)\|\nabla f(X_i^{k})\|_F^2 \right.\\
			& \qquad\qquad \left. +  \frac{\beta_i}{2} \|X_i^k - Y_i^k- \Lambda_i^k/\beta_i\|_F^2 + \left(\frac{\lambda_1+\beta_i}{2}-\frac{r^2}{\beta_i}\right)\|X_i^{k}-X_i^{k-1}\|_F^2 \right).
			\label{eq:x_bound}
		\end{aligned}
	\end{equation*}
	which immediately yields that $\{X_i^k\}$ and $\{\|\nabla f(X_i^{k})\|_F\}$ are bounded for  $\beta_i \geq  2r ~ (\forall i \in [d])$. Then, the boundedness of $\{\Lambda_i^k\}$ can be derived from \eqref{PRSSC_eq0}.  Next, prove the boundedness of $\{Y_i^k\}$. By \eqref{PRSSC_lambda}, it has
	\begin{equation*}
		\|Y_i^{k+1}\|_F \leq \|X_i^{k+1}\|_F + \frac{1}{\beta_i}(\|\Lambda_i^{k+1}\|_F + \|\Lambda_i^{k}\|_F),
	\end{equation*}
	which implies that $\{Y^k\}$ is bounded. Overall, the sequence  $\{(\{Y_i^k\}, \{X_i^k\}; \{\Lambda_i^k\})\}$ is bounded.
	
	Now we prove the remaining part of the lemma. First, since $\{(\{Y_i^k\}, \{X_i^k\}; \{\Lambda_i^k\})\}$ is bounded and the augmented Lagrangian function $\mathcal{L}_{\boldsymbol{\beta}}(\{Y_i\}, \{X_i\}; \{\Lambda_i\})$ is continuous, the sequence $\{\mathcal{L}_{\boldsymbol{\beta}}(\{Y_i^k\}, \{X_i^k\}; \{\Lambda_i^k\})\}$ is bounded below. This combined with the nonincreasing property established in Lemma \ref{PRSSC_nonincreasing} implies that $\{\mathcal{L}_{\boldsymbol{\beta}}(\{Y_i^k\}, \{X_i^k\}; \{\Lambda_i^k\})\}$ must converge. Furthermore, under the condition $\beta_i\geq2r$, we have
	\begin{equation*}
		c_i:=\frac{\lambda_1+\beta_i}{2}	-\frac{r^2}{\beta_i} \geq\frac{\lambda_1+r}{2}>0,~ \forall i\in[d].
	\end{equation*}
	It follows from \eqref{PRSSC_bound_1} that
	\begin{equation*}
		0\leq
		\sum_{i=1}^{d}c_i
		\|X_i^k-X_i^{k-1}\|_F^2 \leq \mathcal{L}_{\boldsymbol{\beta}}(\{Y_i^{k-1}\}, \{X_i^{k-1}\}; \{\Lambda_i^{k-1}\})- \mathcal{L}_{\boldsymbol{\beta}}(\{Y_i^k\}, \{X_i^k\}; \{\Lambda_i^k\}).
	\end{equation*}
	Since $\{\mathcal{L}_{\boldsymbol{\beta}}(\{Y_i^k\}, \{X_i^k\}; \{\Lambda_i^k\})\}$ converges, the difference between two consecutive terms tends to zero. Thus, 
	\begin{eqnarray*}
		\lim_{k\rightarrow \infty} \|X_i^{k+1}-X_i^k\|_F=0.
	\end{eqnarray*}
	Similarly, it follows from \eqref{PRSSC_eq2} that
	\begin{eqnarray*}
		\lim_{k\rightarrow \infty} \|\Lambda_i^{k+1}-\Lambda_i^k\|_F = 0.
	\end{eqnarray*}
	Moreover, it follows from \eqref{PRSSC_lambda} that
	\begin{equation*}
		Y_i^{k+1}-Y_i^k = X_i^{k+1}-X_i^k  + \frac{1}{\beta_i}(\Lambda_i^{k+1} - \Lambda_i^{k}) - \frac{1}{\beta_i}(\Lambda_i^{k}-\Lambda_i^{k-1}),
	\end{equation*}
	which means
	\begin{equation*}
		\|Y_i^{k+1}-Y_i^k\|_F \leq \|X_i^{k+1}-X_i^k\|_F  + \frac{1}{\beta_i}\|\Lambda_i^{k+1} - \Lambda_i^{k}\|_F + \frac{1}{\beta_i}\|\Lambda_i^{k}-\Lambda_i^{k-1}\|_F.
	\end{equation*}
	By taking the limit on both sides of the above equation, we obtain
	\begin{eqnarray*}
		\lim_{k\rightarrow \infty} \|Y_i^{k+1}-Y_i^k\|_F = 0.
	\end{eqnarray*}
	The proof is completed.
\end{proof}

Combining the nonincreasing property established in Lemma \ref{PRSSC_nonincreasing} with the boundedness result in Lemma \ref{PRSSC_bound}, we conclude that the augmented Lagrangian sequence $\{\mathcal{L}_{\boldsymbol{\beta}}(\{Y_i^k\}, \{X_i^k\}; \{\Lambda_i^k\})\}$ converges. Furthermore, Lemma \ref{PRSSC_bound} establishes the asymptotic regularity of the generated sequence. Based on these results, we further characterize the optimality properties of its accumulation points in the following theorem.

\begin{theorem}\label{PRSSC_converge1}
	Let $\{(\{Y_i^k\}, \{X_i^k\}; \{\Lambda_i^k\})\}$ be the sequence generated by Algorithm \ref{PRSSC_admm} and $\boldsymbol{\beta} \geq 2 r$. Then any accumulation point of $(Y^*, \{X_i^*\}, \{\Lambda_i^*\})$ is a stationary point and also a strict local optimum of  \eqref{eq_PRSSC}.
\end{theorem}
\begin{proof}
	Lemma  \ref{PRSSC_bound} has already demonstrated the boundedness of $\{(\{Y_i^k\}, \{X_i^k\}; \{\Lambda_i^k\})\}$ and the convergence of $\{\mathcal{L}_{\boldsymbol{\beta}}(\{Y_i^k\}, \{X_i^k\}, \{\Lambda_i^k\})\}$. Hence, $\{(\{Y_i^k\}, \{X_i^k\}; \{\Lambda_i^k\})\}$ has at least one limit point. Furthermore, for any $(Y^*, \{X_i^*\}, \{\Lambda_i^*\})$ in the set of all limit points, there exists a convergent sequence $\{(\{Y_i^{k_j}\}, \{X_i^{k_j}\}, \{\Lambda_i^{k_j}\})\}$ satisfying
	\begin{equation*}
		\lim\limits_{j\rightarrow \infty} (\{Y_i^{k_j}\}, \{X_i^{k_j}\}, \{\Lambda_i^{k_j}\}) =(\{Y_i^*\}, \{X_i^*\}, \{\Lambda_i^*\}).
	\end{equation*}
	According to the iterative framework of the $Y_i$-subproblem, it has  $Y_i^{k_j} = P_{\mathcal{C}_i} ( Y_i^{k_j} - \alpha \nabla h(Y_i^{k_j})$). Letting $k_j$ tend to $\infty$ yields
	\begin{equation*}
		Y_i^* = P_{\mathcal{C}_i} ( Y_i^* - \alpha \nabla h(Y^*)),
	\end{equation*}
	which indicates that $Y_i^*\in\mathcal{C}_i$. Then, by taking the limit on both sides of \eqref{PRSSC_lambda}, it reaches that
	\begin{equation*}
		X_i^* - Y_i^*=0,
	\end{equation*}
	This combination with $Y_i^*\in\mathcal{C}_i$ indicates that $(\{Y_i^*\}, \{X_i^*\}, \{\Lambda_i^*\})$ is a feasible solution. Moreover, the second equation in \eqref{PRSSC_optimal} can be achieved by taking limits on both sides of  \eqref{PRSSC_first-x}. Therefore, $(\{Y_i^*\}, \{X_i^*\}, \{\Lambda_i^*\})$ is a stationary point of \eqref{eq_PRSSC}.
	
	Finally, it follows from Theorem \ref{PRSSC_th1} that $(\{Y_i^*\}, \{X_i^*\})$ is a strictly locally optimal solution to \eqref{eq_PRSSC}.  The proof is complete.
\end{proof}

\subsubsection{Complexity Analysis}

This part analyzes the computational complexity of Algorithm \ref{PRSSC_admm}. The overall computational complexity of Algorithm \ref{PRSSC_admm} is $\mathcal{O}(k_1(k_2snm+pm^2+m^3+m^2n))$, where 
$k_1$ and $k_2$ represent the iteration steps for Algorithm \ref{PRSSC_admm} and the Newton method for updating $Y_i$, respectively. This complexity primarily stems from the following three components.
Firstly, the main load for $Y_i$-subproblem is to compute $\left(\nabla^2 h(Y_i^k)\right)_{ \textrm{T}^k\overline{\textrm{T}}^k}\textrm{vec}\left((Y_i^k)_{\overline{\textrm{T}}^k}\right)$, whose computational complexity is $\mathcal{O}(sn_i(m-s))$. Once each component is determined, solving the  Newton equations incurs computational complexity of $\mathcal{O}(s^3)$. Therefore, the computational complexity of updating $Y_i$ is  $\mathcal{O}(s^3+sn_i(m-s))$ per iteration. Secondly, for updating $X_i$
the $X_i$ subproblem primarily involves matrix addition, multiplication, and matrix inversion, with a computational complexity of $\mathcal{O}(pm^2+m^2n_i+m^3)$. Finally, updating $\Lambda_i$ only involves matrix addition with a computational complexity of $\mathcal{O}(mn_i)$.

\subsection{Dictionary Determination via Support Points}

The choice of dictionary plays a crucial role in dictionary-based subspace clustering, since its representativeness directly affects the quality of the subsequent coefficient estimation. Existing methods typically construct the dictionary using either the entire dataset or a small subset selected at random. The former incurs substantial computational and storage costs for large-scale data, whereas the latter does not explicitly account for the representativeness of dictionary atoms and may therefore fail to adequately preserve the underlying data distribution. 
To overcome these challenges, we employ the support points (SP) to determine the dictionary atoms, which characterize a distribution through energy-distance minimization and therefore provide a distribution-preserving representation using only a limited number of points \cite{qu2026fast}.

Let $Z=[z_1,\ldots,z_n]\in\mathbb{R}^{p\times n}$ be the observed data matrix and $D=[d_1,\ldots,d_m]\in\mathbb{R}^{p\times m} (m\ll n)$ denote a dictionary containing $m$ atoms. We determine $D$ by solving
\begin{equation}	\label{eq:sp_dictionary}
	D\in \arg\min_{d_1,\ldots,d_m}	\left\{	\frac{2}{mn} \sum_{i=1}^{m}\sum_{\ell=1}^{n}
	\|z_{\ell}-d_i\|_2	-	\frac{1}{m^2}	\sum_{i=1}^{m}\sum_{j=1}^{m} \|d_i-d_j\|_2	\right\}.
\end{equation}
The first term in \eqref{eq:sp_dictionary} measures the discrepancy between the dictionary and the empirical data distribution and forces the dictionary atoms to remain representative of the observed samples. In contrast, the second term promotes dispersion among the dictionary atoms and prevents them
from concentrating excessively in local high-density regions. Hence, \eqref{eq:sp_dictionary} balances data representativeness and dictionary diversity, allowing a small number of atoms to retain the dominant distributional structure of $Z$.

\begin{remark}
	Suppose that the data are generated from $c$ underlying subspaces $\{\mathcal{S}_k\}_{k=1}^{c}$ with $r_k=\dim(\mathcal{S}_k)$. In the ideal case where these subspaces are independent, at least
	\begin{equation}
		\label{eq:number_sp}
		m\geq \sum_{k=1}^{c}(r_k+1)
	\end{equation}
	support points are sufficient to characterize their geometric structures. In practical applications, however, the subspaces may be correlated or intersecting, and thus \eqref{eq:number_sp} is mainly used as a reference for choosing the dictionary size rather than as a strict requirement.
\end{remark}

Note that although problem \eqref{eq:sp_dictionary} is nonconvex, its objective admits a
difference-of-convex (DC) structure. To solve it efficiently, the
convex-concave procedure (CCP) can be employed. Let $ D^{(k)}=[d_1^{(k)},\ldots,d_m^{(k)}]$ be the current iterate. For the first term of \eqref{eq:sp_dictionary}, the nonsmooth Euclidean norm is majorized at $d_i^{(k)}$ by
\begin{equation*}
	\|z_{\ell}-d_i\|_2	\leq	\frac{\|z_{\ell}-d_i\|_2^2}	{2\|z_{\ell}-d_i^{(k)}\|_2}	+ \frac{\|z_{\ell}-d_i^{(k)}\|_2}{2},
\end{equation*}
while the concave part associated with $-\|d_i-d_j\|_2$ is replaced by its first-order approximation. This yields the following convex surrogate problem 
\begin{align}
	\min_{d_1,\ldots,d_m}\quad 	&	\frac{2}{mn}	\sum_{i=1}^{m}\sum_{\ell=1}^{n}	\left[	\frac{\|z_{\ell}-d_i\|_2^2}	{2\|z_{\ell}-d_i^{(k)}\|_2}	+	\frac{\|z_{\ell}-d_i^{(k)}\|_2}{2} \right]	\nonumber\\
	&-	\frac{1}{m^2}	\sum_{\substack{i,j=1\\i\neq j}}^{m}	\left[	\|d_i^{(k)}-d_j^{(k)}\|_2	+	\frac{	2(d_i-d_i^{(k)})^{\top}	(d_i^{(k)}-d_j^{(k)})}{	\|d_i^{(k)}-d_j^{(k)}\|_2}	\right].
	\label{eq:sp_surrogate}
\end{align}

Since \eqref{eq:sp_surrogate} is convex and separable with respect to each $d_i$, its minimizer can be obtained explicitly. By setting the first-order optimality condition with respect to $d_i$ to zero, we obtain
\begin{equation}	\label{eq:sp_update}
	d_i^{(k+1)}	=	q_i^{-1}	\left[\frac{n}{m}	\sum_{\substack{j=1\\j\neq i}}^{m}\frac{		d_i^{(k)}-d_j^{(k)}}{\|d_i^{(k)}-d_j^{(k)}\|_2}	+ \sum_{\ell=1}^{n}	\frac{z_{\ell}}{\|d_i^{(k)}-z_{\ell}\|_2}\right],
\end{equation}
where $q_i=\sum_{\ell=1}^{n}{\|d_i^{(k)}-z_{\ell}\|_2^{-1}}.$

The following rules are defined using the support point dictionary:
\begin{itemize}
	\item[Step 1:] Starting from initial dictionary $D^{(0)}$, update the atoms according to $\eqref{eq:sp_update}$ until convergence.
	\item[Step 2:] Use the resulting support points as the dictionary $D^{*}$ in subsequent subspace representation models.
\end{itemize}

\begin{remark}
	\begin{itemize}
		\item[(1)] Under a compact convex feasible set, any accumulation point generated by the above CCP scheme is a local minimizer of \eqref{eq:sp_dictionary}. 
		\item[(2)] The computational cost for obtaining $m$ support points is  $\mathcal{O}\bigl(m(m+n)p\bigr)$ per outer CCP iteration, which is considerably more attractive than using all $n$ samples as dictionary when $m\ll n$.
		\item[(3)] If the dictionary is additionally required to consist of observed samples, i.e., $D\subseteq Z$, the continuous support points can be mapped sequentially to their nearest unused observations, following the nearest-neighbor projection strategy in \cite{qu2026fast}. 
	\end{itemize}
\end{remark}

\section{Numerical Experiments}\label{exp}

\begin{table}[!b]
	\centering
	\caption{Characteristics for the datasets.}
	\label{PRSSC_datasets}
	\begin{tabular}{c c c c}
		\noalign{\smallskip}\hline\noalign{\smallskip}
		Datasets & Samples  	& Dimension	    & Classes\\
		\noalign{\smallskip}\hline\noalign{\smallskip}
		EYaleB	& 2414		& 256 			& 38\\
		AR		& 2600		& 192 			& 100\\
		Coil100 & 7200	    & 1024 			& 100\\
		USPS	& 9298 		& 256			& 10\\
		Network & 25192		& 41			& 2\\
		MNIST	& 70000		& 784 			& 10\\
		\noalign{\smallskip}\hline\noalign{\smallskip}
	\end{tabular}
\end{table}

In this section, we evaluate the effectiveness of the proposed PRSSC method through extensive numerical experiments on six real-world datasets, namely, EYaleB\cite{lee2005acquiring}, AR\cite{martinez1998ar}, Coil100\cite{nayar1996columbia}, USPS\cite{hull1994database}, Network Intrusion\cite{cieslak2006combating}, and MNIST\cite{lecun1998gradient}. Table \ref{PRSSC_datasets} summarizes the main characteristics of these datasets. All numerical experiments are conducted on MATLAB (R2022a) under the Windows environment with an Intel(R) Core(TM) i7 CPU @2.10 GHz and 32 GB of RAM. We first describe the experimental settings, including the competing methods, evaluation metrics, and parameter configurations, and then present and discuss the numerical results.

\subsection{Experimental Setting}

\subsubsection{Comparison of Methods and Evaluation Metrics}

To assess the clustering performance of the proposed PRSSC method, we compare it with several representative subspace clustering methods, including the centralized methods SSC \cite{Elhamifar2013}, LRR \cite{Liu2013lrr}, and LSR \cite{Lu2012}, as well as the parallel methods OSRC \cite{chen2025online}, TSSRC \cite{chen2023two}, and OENSC \cite{qu2026fast}. 
For a fair comparison, the implementations of all competing methods were obtained from the authors' publicly available code or other publicly accessible sources and were used without modification. The associated parameters were carefully tuned according to the recommendations and experimental settings reported in the corresponding references.

Clustering performance is evaluated using three widely adopted metrics\cite{christopher2008introduction}: clustering accuracy (ACC), normalized mutual information (NMI), and purity. Each metric takes values in the interval $[0,1]$, with a larger value indicating better clustering performance.

\begin{table}[!b]
	\centering
	\caption{The clustering performance (\%) comparison.}
	\label{tb_PRSSC_exp}
	\begin{tabular}{l l c c c c c c c}
		\noalign{\smallskip}\hline\noalign{\smallskip}
		\multirow{2}{*}{Dataset} & \multirow{2}{*}{Metric} & \multicolumn{7}{c}{Methods} \\
		\cmidrule(lr){3-9}
		& & SSC & LRR & LSR & OSRC & TSSRC & OENSC & PRSSC \\
		\noalign{\smallskip}\hline\noalign{\smallskip}
		
		\multirow{3}{*}{EYaleB} & ACC & 61.18 & 65.37 & 68.85 & 73.55 & 69.10 & 75.49 & \textbf{76.06} \\
		& NMI & 67.13 & 68.75 & 70.12 & 69.65 & 73.90 & 76.17 & \textbf{77.18} \\
		& Purity & 62.92 & 68.95 & 72.78 & 71.67 & 71.96 & 72.50 & \textbf{75.14} \\
		\noalign{\smallskip}\hline\noalign{\smallskip}
		
		\multirow{3}{*}{AR} & ACC & 64.75 & 63.16 & 67.23 & 72.71 & 74.10 & 74.23 & \textbf{81.92} \\
		& NMI & 67.13 & 68.75 & 70.90 & 68.25 & 69.95 & 73.47 & \textbf{77.55} \\
		& Purity & 65.28 & 66.58 & 73.69 & 69.27 & 67.56 & 71.79 & \textbf{80.77} \\
		\noalign{\smallskip}\hline\noalign{\smallskip}
		
		\multirow{3}{*}{Coil100} & ACC & 59.58 & 57.47 & 57.08 & 77.89 & 78.68 & 79.35 & \textbf{83.96} \\
		& NMI & 62.78 & 64.28 & 62.18 & 72.75 & 72.66 & 71.79 & \textbf{80.87} \\
		& Purity & 61.58 & 62.19 & 66.24 & 76.47 & 75.43 & 76.43 & \textbf{86.81} \\
		\noalign{\smallskip}\hline\noalign{\smallskip}
		
		\multirow{3}{*}{USPS} & ACC & 59.14 & 57.79 & 62.58 & 70.24 & 71.73 & 72.09 & \textbf{77.95} \\
		& NMI & 62.96 & 63.54 & 65.53 & 69.33 & 68.57 & 69.67 & \textbf{70.04} \\
		& Purity & 61.27 & 61.04 & 63.26 & 64.67 & 61.31 & 64.83 & \textbf{69.62} \\
		\noalign{\smallskip}\hline\noalign{\smallskip}
		
		\multirow{3}{*}{Network} & ACC & - & - & - & 86.69 & 84.95 & 85.81 & \textbf{88.75} \\
		& NMI & - & - & - & 85.64 & 84.26 & 85.26 & \textbf{86.22} \\
		& Purity & - & - & - & 89.32 & 88.37 & 88.76 & \textbf{90.57} \\
		\noalign{\smallskip}\hline\noalign{\smallskip}
		
		\multirow{3}{*}{MNIST} & ACC & - & - & - & 50.40 & 52.45 & 54.88 & \textbf{60.20} \\
		& NMI & - & - & - & 48.16 & 47.35 & 51.09 & \textbf{55.53} \\
		& Purity & - & - & - & 54.63 & 54.82 & 59.85 & \textbf{64.73} \\
		\noalign{\smallskip}\hline\noalign{\smallskip}
	\end{tabular}
	\begin{flushleft}
		\small \qquad Note: ``-'' indicates out-of-memory.
	\end{flushleft}
\end{table}
\begin{table}[t]
	\centering
	\caption{The runtime (seconds) of all compared methods.}
	\label{tb_PRSSC_times}
	\small
	\begin{tabular}{l c c c c c c c}
		\toprule
		Dataset & SSC & LRR & LSR & OSRC & TSSRC & OENSC & PRSSC \\
		\midrule
		EYaleB  & 61.59 & 33.34 & 2.75 & 2.58 & 2.16 & 1.95 & \textbf{1.65} \\
		AR      & 125.20 & 31.71 & \textbf{1.18} & 8.93 & 8.59 & 7.42 & 2.48 \\
		Coil100 & 1356.28 & 225.39 & 71.90 & 74.97 & 59.28 & 49.40 & \textbf{26.70} \\
		USPS    & 1841.10 & 140.32 & 25.80 & 21.01 & 16.82 & 13.57 & \textbf{12.89} \\
		Network & - & - & - & 56.31 & 47.04 & 5.64 & \textbf{3.81} \\
		MNIST   & - & - & - & 193.68 & 266.39 & 185.30 & \textbf{165.39} \\
		\bottomrule
	\end{tabular}
\end{table}

\subsubsection{Algorithm Settings}

The proposed model \eqref{PRSSC} involves two key parameters: the regularization parameter $\lambda$ and the sparsity parameter $s$. To select appropriate parameter values, their are selected by a grid-search strategy over the candidate set $\lambda \in \{2^{-7}, 2^{-6}, \ldots, 2^7\}$ and $s \in \{ 5, 10, 15, 20\}$ in the experiments. Specifically, the numerical performance of PRSSC is evaluated for each candidate pair $(\lambda, s)$, and the resulting performance is used to determine the parameter configuration adopted in the experiments.
For all datasets, the number of support points $m$ is set to $10c$, where $c$ denotes the number of classes. The PRSSC iterations are terminated when the generated sequence satisfies
\begin{eqnarray*}
	\max\left\{ \frac{ \|X_i^{k+1} - Y_i^{k+1}\|_F}{1 + \|X_i^{k+1}\|_F},  \frac{\| X_i^{k+1} - X_i^{k}\|_F}{1 + \|X_i^k\|_F} \right\} \leq 10^{-3},~ \forall i\in[d]
\end{eqnarray*}
or when the maximum number of iterations, set to 100, is reached. To mitigate the influence of randomness arising from initialization, each experiment is independently repeated 30 times.

\subsection{Experimental Results}

The clustering performance comparison is reported in Table~\ref{tb_PRSSC_exp}; the best results are highlighted in bold. The following conclusions can be observed from this table:

\begin{itemize}
	\item Our PRSSC achieves the best performance on all datasets. In particular, it obtains ACC values of 81.92\%, 83.96\%, and 60.20\% on the AR, Coil100, and MNIST datasets, respectively, outperforming the best competing methods by 7.69\%, 4.61\%, and 5.32\%. These results demonstrate the effectiveness of the $\ell_{2,0}$ row-sparse constraint in selecting representative dictionary samples and constructing discriminative subspace representations.	
	
	\item Compared with centralized methods, PRSSC achieves substantial improvements across all datasets. Specifically, PRSSC improves the ACC by 7.21\%, 14.69\%, 24.38\%, and 15.37\% on the EYaleB, AR, Coil100, and USPS datasets, respectively. This advantage indicates that the proposed row-sparse formulation can more effectively exploit the underlying relationships among samples.
	
	\item Compared with the parallel methods, PRSSC also exhibits superior performance. In particular, its ACC improves by 7.69\%, 4.61\%, and 5.32\% on the AR, Coil100, and MNIST datasets, respectively. This illustrates the effectiveness of PRSSC in combining representative sample selection with row-sparse subspace representation.
\end{itemize}

Table~\ref{tb_PRSSC_times} presents the runtime comparison of different methods, whcih further shows the computational advantage of PRSSC. Among the parallel methods, PRSSC achieves the shortest runtime on all six datasets. Compared with the fastest competing parallel OENSC method, PRSSC reduces the runtime by approximately 15.38\%, 66.58\%, 45.95\%, and 32.45\% on EYaleB, AR, USPS, and Network, respectively. The advantage is particularly pronounced on large-scale datasets: on Network, PRSSC requires only 3.81 seconds, reducing the runtime by 93.23\% and 91.90\% relative to OSRC and TSSRC, respectively. Overall, PRSSC provides a favorable balance between clustering performance and computational efficiency, demonstrating its effectiveness and scalability for large-scale subspace clustering.

\begin{figure}[t]
	\centering
	\subfloat[ACC on Coil100]{\includegraphics[width=0.33\hsize]{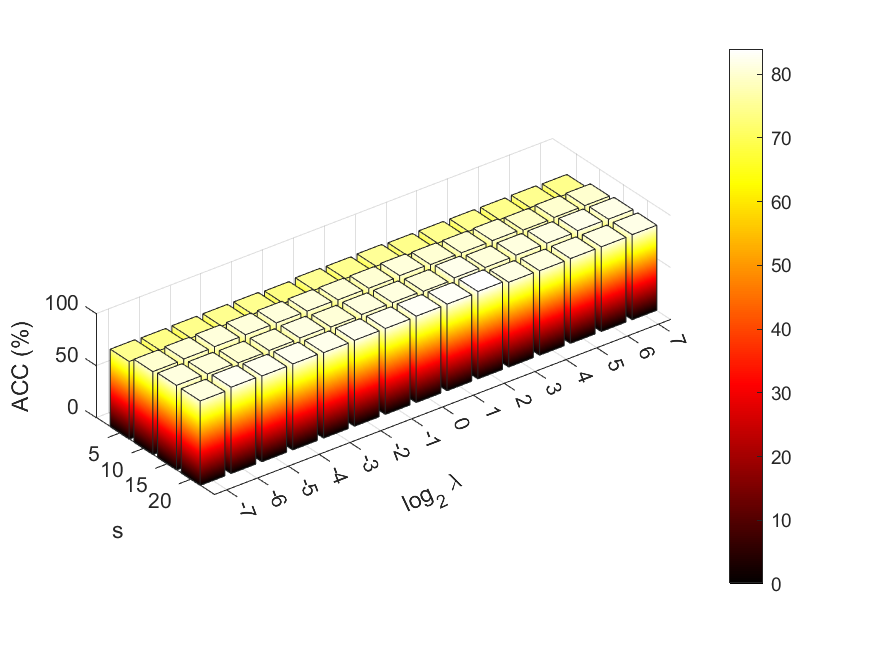}}
	\subfloat[NMI on Coil100]{\includegraphics[width=0.33\hsize]{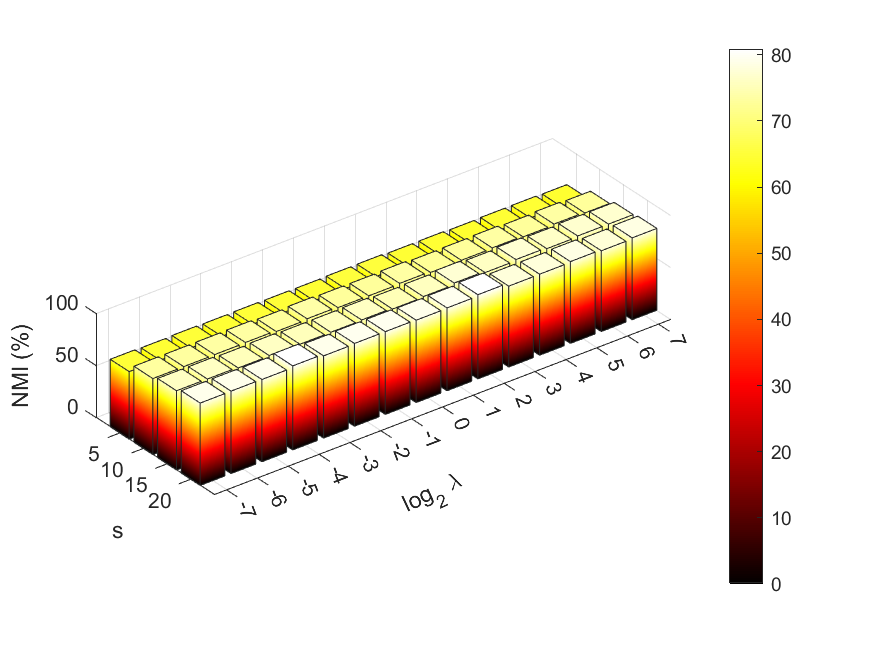}}
	\subfloat[Purity on Coil100]{\includegraphics[width=0.33\hsize]{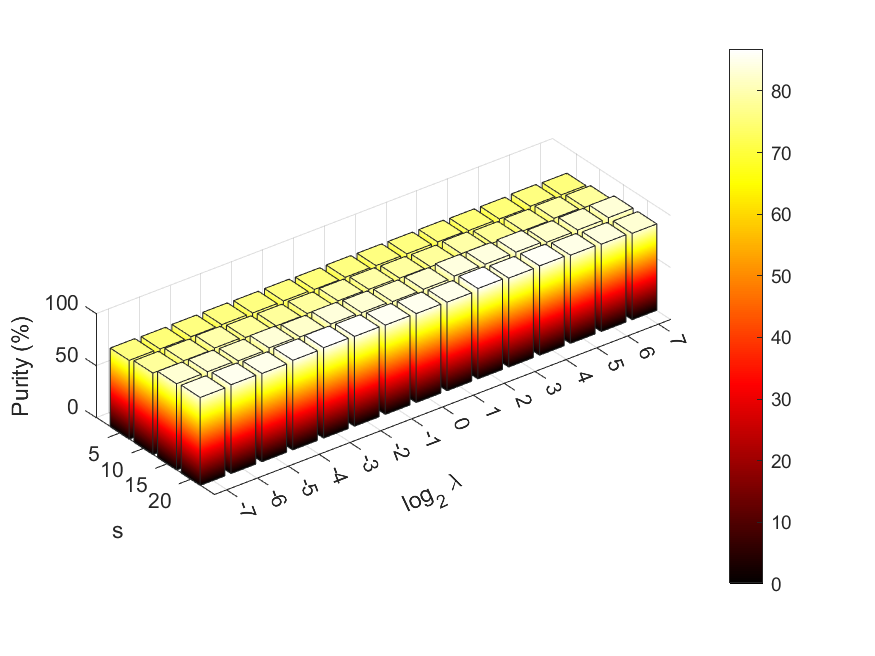}}\\
	\subfloat[ACC on USPS]{\includegraphics[width=0.33\hsize]{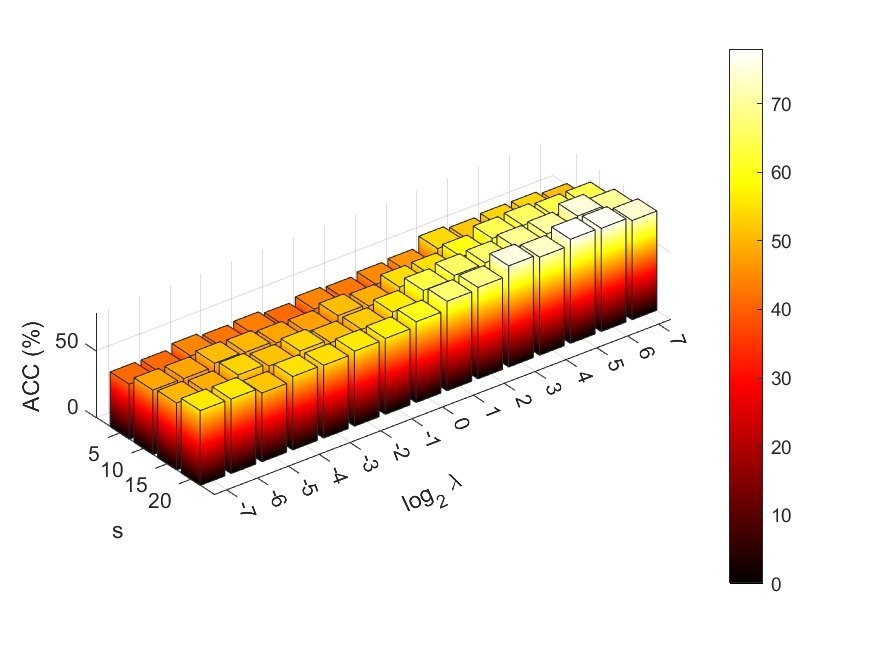}}
	\subfloat[NMI on USPS]{\includegraphics[width=0.33\hsize]{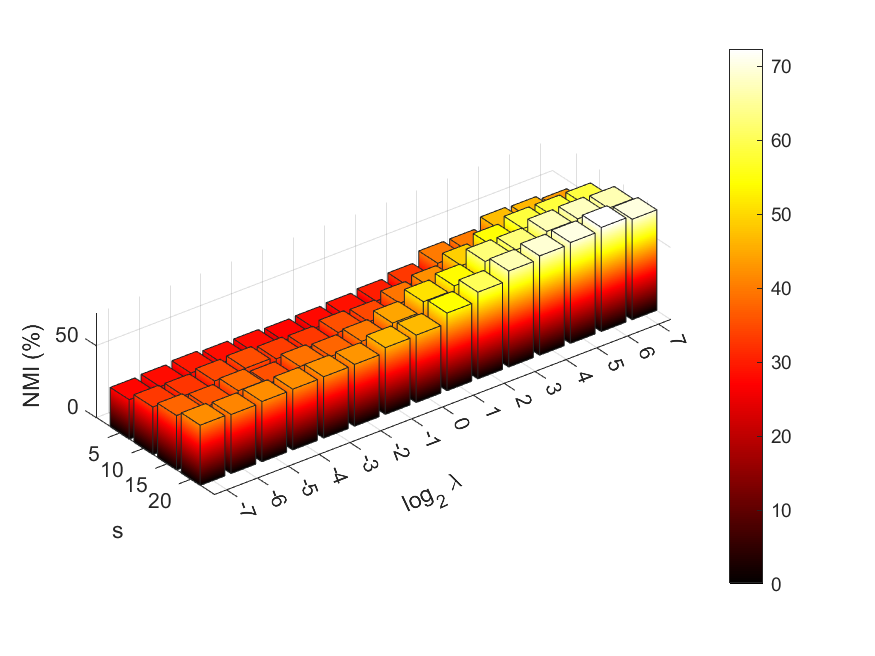}}
	\subfloat[Purity on USPS]{\includegraphics[width=0.33\hsize]{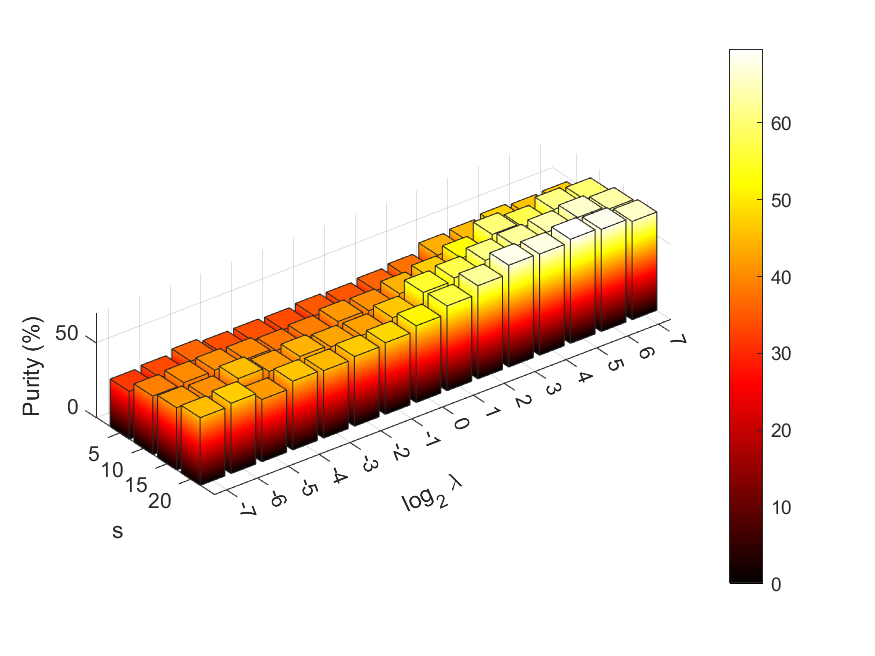}}
	\caption{The effect of parameters on Coil100 and USPS.}
	\label{fig_PRSSC_par}
\end{figure}

\subsection{Parameter Analysis}

There are two parameters in model \eqref{PRSSC}: the regularization parameter $\lambda$ and the sparsity parameter $s$. Figure \ref{fig_PRSSC_par} illustrates the impact of these parameters on clustering performance for the Coil100 and USPS datasets. The following conclusions can be drawn from the figure:
\begin{itemize}
	\item The parameters $\lambda$ and $s$ have a significant impact on the clustering performance of PRSSC, but the extent of this impact varies depending on the dataset. Specifically, $\lambda$ plays a more prominent role; through Frobenius regularization, it promotes the clustering of highly correlated samples into the same cluster, while $s$ controls the sparsity of the coefficient matrix. As shown in the figure, performance metrics on the USPS dataset fluctuate more significantly with changes in $\lambda$, indicating that this dataset is more sensitive to Frobenius regularization.
	\item  The sparsity parameter $s$ yields a more pronounced improvement in NMI and Purity on Coil100, but its effect on ACC does not follow a consistent trend. Nevertheless, appropriately controlling sparsity can significantly optimize the algorithm’s computational efficiency, offering particular advantages when processing high-dimensional data.
\end{itemize}

\subsection{Robustness Analysis}

In this part, we investigate the robustness of compared methods to different noises. To demonstrate the robustness of the proposed method, we conduct a comprehensive study on USPS with various two types of non-Gaussian noise, including
\begin{itemize}
	\item Type-I: Salt-and-pepper noise with percentages $\{ 5\%, 10\%, 15\%, 20\%\}$.
	\item Type-II: Speckle noise with percentages $\{ 5\%, 10\%, 15\%, 20\%\}$.
\end{itemize}

Figure \ref{fig_noise} presents the clustering performance under different levels of noise. It can be concluded that our PRSSC maintains significant performance advantage over the other methods as the noise level increases. 
In particular, for Speckle noise, PRSSC maintains more than 76\% for ACC and 70\% for NMI even at 20\% noise, whereas the performance of the other methods drops sharply. These results highlight that the proposed methods not only achieve the best performance in clean data scenarios, but also maintain their advantage under significant noise, making them well-suited for real-world applications where data is often contaminated with different types of noise.

\begin{figure}[t]
	\centering
	\subfloat[ACC (Salt)]{\includegraphics[width=0.3\hsize]{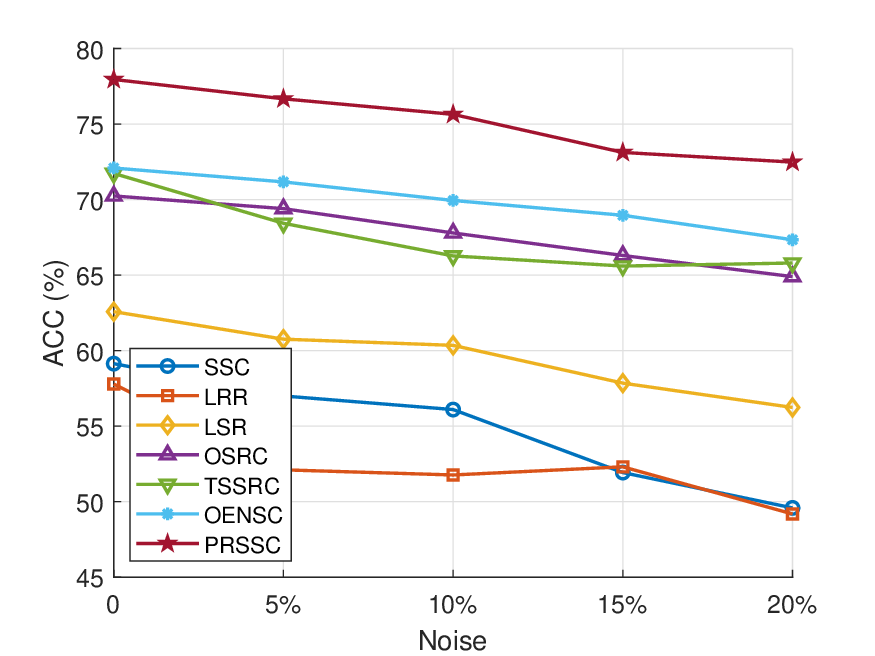}}
	\subfloat[NMI (Salt)]{\includegraphics[width=0.3\hsize]{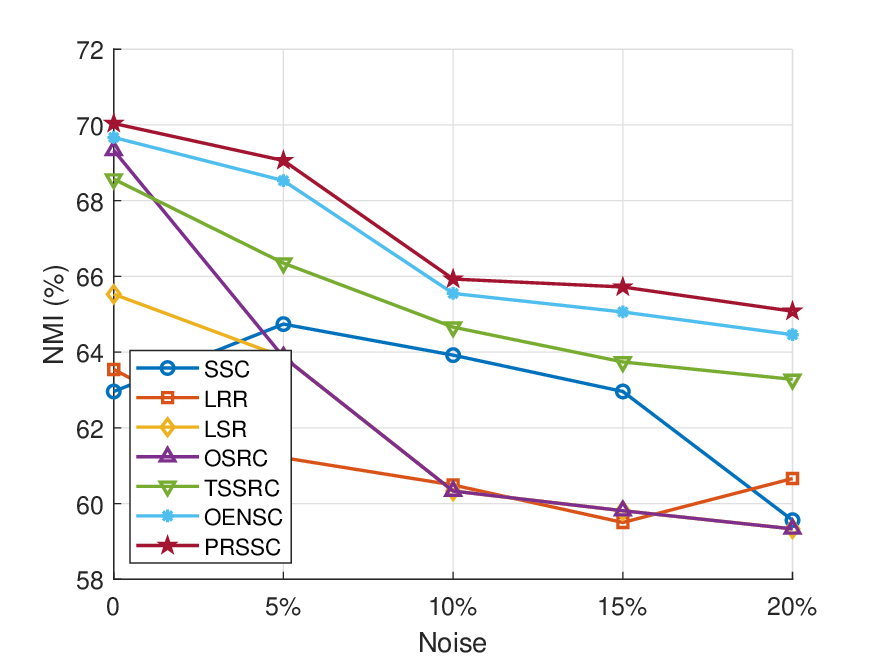}}
	\subfloat[Purity (Salt)]{\includegraphics[width=0.3\hsize]{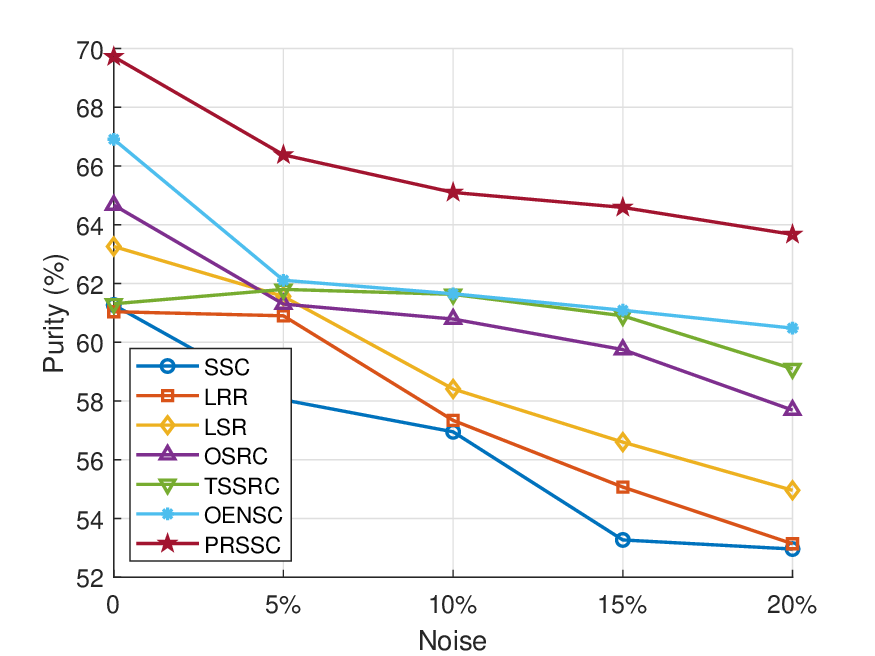}}\\
	\subfloat[ACC (Speckle)]{\includegraphics[width=0.3\hsize]{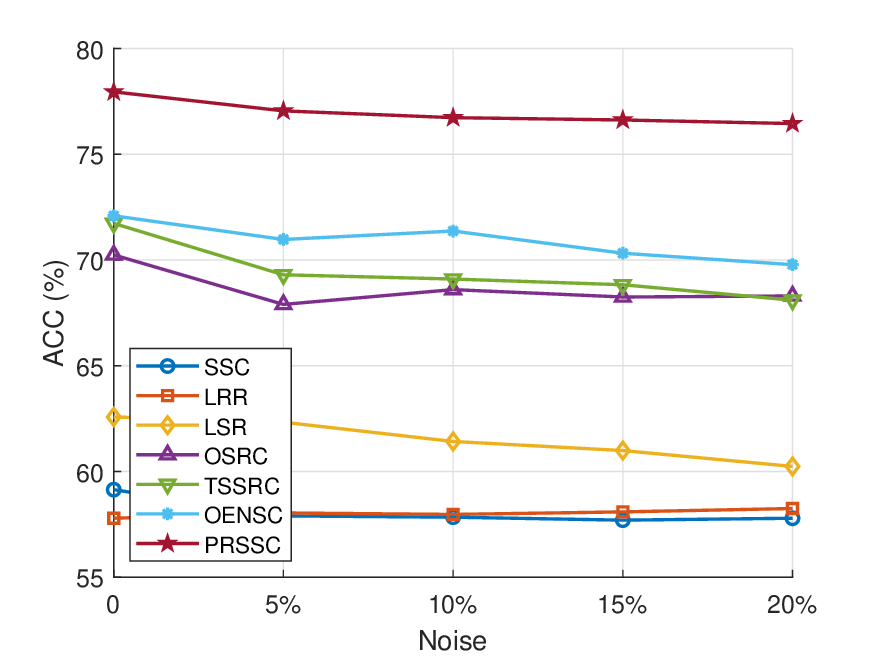}}
	\subfloat[NMI (Speckle)]{\includegraphics[width=0.3\hsize]{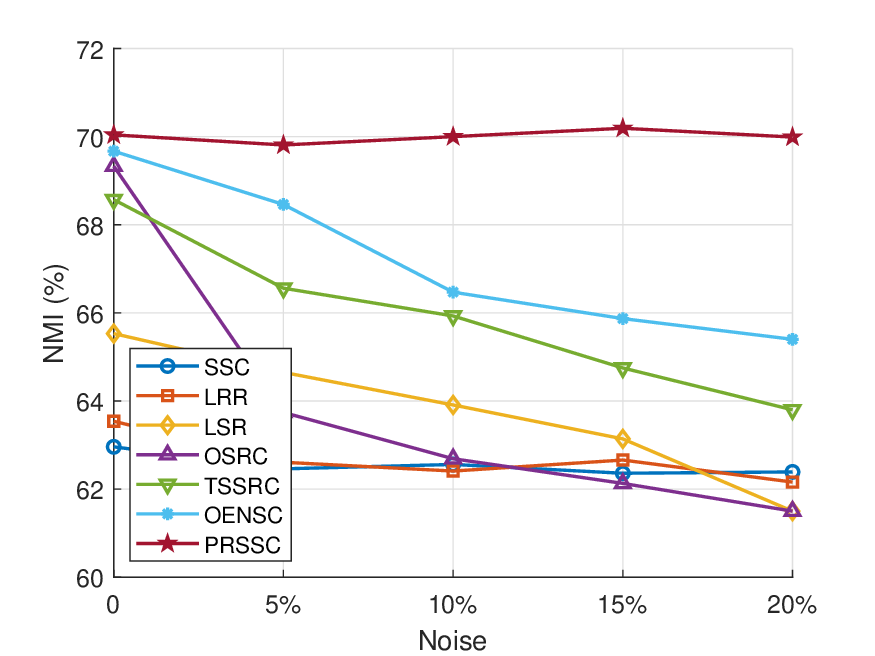}}
	\subfloat[Purity (Speckle)]{\includegraphics[width=0.3\hsize]{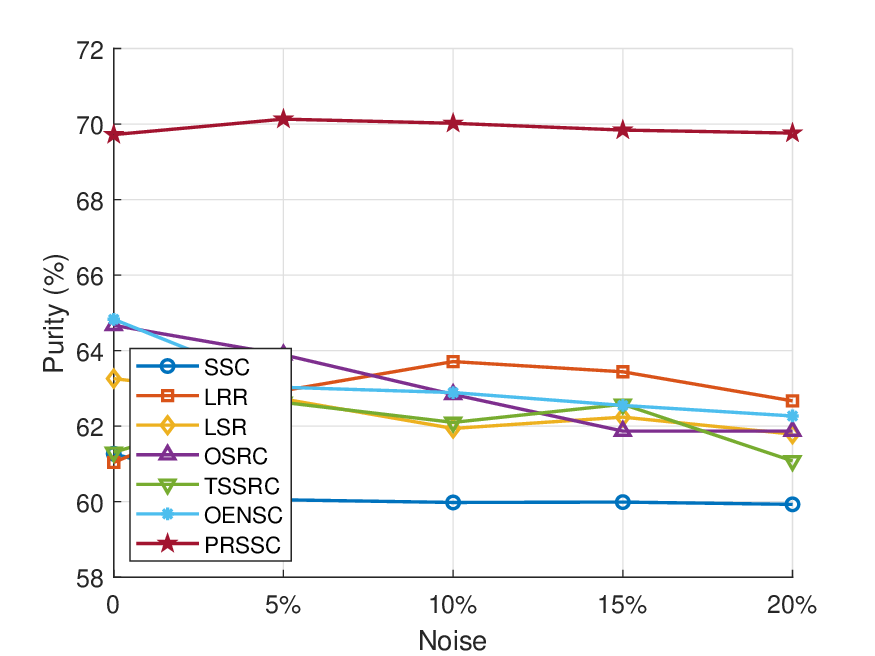}}\\
	\caption{The clustering performance on USPS with different types of noise.}
	\label{fig_noise}
\end{figure}

\section{Conclusions and Future Works}\label{con}

This paper proposes a new parallel row-sparse subspace clustering model by integrating $\ell_{2,0}$ sparsity constraints with Frobenius norm regularization into a unified framework. Compared with traditional subspace clustering methods, PRSSC demonstrates significant computational efficiency and clustering accuracy when handling large-scale, high-dimensional data; particularly in parallel computing environments, it effectively balances local data sparsity and global consistency. We further investigate the optimality conditions of the proposed model and develop an efficient optimization algorithm by combining the augmented Lagrangian method with the Newton method, together with a theoretical convergence analysis. Furthermore, a support-point-based dictionary initialization strategy is introduced to address the challenges of dictionary construction in parallel architectures. Finally, the superiority of the proposed method in terms of clustering performance, robustness, and computational efficiency is validated on six real-world datasets.

Despite these advantages, PRSSC still has some limitations. First, the parameters are selected through grid search, which may increase computational costs. Second, the quality of dictionary construction may affect clustering performance, particularly for datasets with complex structures. In future work, we will explore adaptive parameter selection and more effective dictionary construction strategies. Furthermore, we will extend PRSSC to large-scale distributed scenarios to improve its scalability and applicability.

\bibliographystyle{siam}

\end{document}